\documentclass[11pt,reqno]{amsart}
\usepackage[letterpaper,textwidth=5.65in,textheight=9in,centering]{geometry}
\usepackage{amssymb,mathtools,microtype,etoolbox}
\usepackage[hidelinks,bookmarksnumbered=true,
 pdftitle={Compact convex ancient solutions to the Gauss curvature flow}]{hyperref}

\newtheorem{theorem}{Theorem}[section]

\newtheorem{proposition}[theorem]{Proposition}
\newtheorem{lemma}[theorem]{Lemma}
\numberwithin{equation}{section}
\newcommand{\R}{\mathbb R}
\newcommand{\U}{\mathcal U}
\DeclareMathOperator{\diam}{diam}
\DeclareMathOperator{\dist}{dist}
\DeclareMathOperator{\intr}{int}
\newcommand{\dd}{\,d}
\makeatletter
\patchcmd{\section}{\scshape}{\bfseries}{}{}
\renewcommand{\@secnumfont}{\bfseries}
\makeatother
\newcommand{\B}{\overline B}

\title[Ancient solutions to the Gauss curvature flow]
{Compact convex ancient solutions\\ to the Gauss curvature flow}
\author{Xu-Jia Wang}
\address{Xu-Jia Wang, Institute for Theoretical Sciences, Westlake University, Hangzhou 310030, China}
\email{wangxujia@westlake.edu.cn}

\author{Ruixuan Zhu}
\address{Ruixuan Zhu}
\email{zhurx15@tsinghua.org.cn}

\date{}
\begin{document}
\begin{abstract}
We classify compact convex ancient solutions to the Gauss curvature flow in \(\mathbb{R}^{n+1}\) 
that shrink to a point at time \(t=0\). We show that the only solutions that sweep out the entire space 
are shrinking spheres. Every other solution sweeps out, up to a rigid motion, a cylinder of the form \(\Omega\times\mathbb{R}^k\), where \(1\leq k\leq n\) and 
\(\Omega\subset\mathbb{R}^{n+1-k}\) is a bounded convex domain. 
Conversely, we establish the existence and uniqueness, up to translations along the \(\mathbb{R}^k\) factor, 
of a compact convex ancient solution sweeping out each such cylinder.
\end{abstract}

\maketitle
\markboth{ANCIENT SOLUTIONS TO THE GAUSS CURVATURE FLOW}{ANCIENT SOLUTIONS TO THE GAUSS CURVATURE FLOW}

\section{Introduction}

Let $M_t=\partial\Omega_t$ be a family of compact convex
hypersurfaces in $\R^{n+1}$, $n\ge2$, moving by the Gauss
curvature flow
\begin{equation}\label{flow}
 \partial_t X=-K\nu,
\end{equation}
where $K$ is the Gauss curvature and $\nu$ the outer unit normal. A solution defined for
all $t<0$ is called \emph{ancient}. Suppose that the flow becomes extinct at the origin as $t \to 0^-$.
 We denote by $\U$ the region it swept,
\begin{equation}\label{Region}
 \U={\Small\text{$\bigcup$}}_{t<0}\partial\Omega_t.
\end{equation}
The solution is called \textit{entire} if $\U=\R^{n+1}$. Our aim is to classify compact convex ancient
solutions according to $\U$.

For the mean curvature flow, a smooth compact convex ancient
solution either is entire or sweeps out, up to a rotation,
a slab $I\times\R^n$, where $I$ is a bounded open interval
\cite{Wang,BLL}.
In the entire case, Wang \cite{Wang} constructed nonround
solutions for every $n\ge2$. It is now known that every entire
solution is either a shrinking sphere or an ancient
oval~\cite{BL,CDZ,DuH,HH}. 
In the non-entire case, the solutions are called ancient pancakes. Within a given slab, uniqueness holds under rotational symmetry~\cite{BLT1}, whereas in general there are infinitely many noncongruent solutions~\cite{BLT2}.

In contrast, the corresponding classification and uniqueness results for the Gauss curvature flow are established in Theorem~1.1 below.

\begin{theorem}\label{classification}
Let $\{M_t\}_{t<0}$ be a compact  ancient convex viscosity solution to \eqref{flow}.
Let $\U$ be the region swept out by the flow. 
Then either $\U=\R^{n+1}$ and the solution is a family of shrinking spheres;
or $\U = \Omega \times \mathbb{R}^k$ for a bounded convex domain 
$\Omega\subset\R^{n+1-k}$, where $1\le k\le n$.

Conversely, for any bounded convex domain $\Omega\subset\R^{n+1-k}$,
there is a unique ancient convex solution to \eqref{flow} that sweeps out
$\U = \Omega \times \mathbb{R}^k$  and becomes extinct at time $t=0$.
\end{theorem}

If the solution is smooth, then it must be strictly convex and the
swept region is $\R^{n+1}$ or, up to a rotation, $\Omega\times\R$
(see Proposition~\ref{smooth}). This differs from the mean curvature
flow, for which a smooth non-entire solution can only sweep out a
slab $I\times\R^n$ \cite{Wang,BLL}.

\subsection*{Related work}

In the plane, the only smooth compact convex ancient solutions
of the curve shortening flow are the shrinking circles and
the Angenent ovals \cite{DHS}. For $n\ge2$, Urbas
\cite{U1,U2} proved existence and uniqueness of a translating soliton over any bounded convex
domain $\Omega\subset\R^n$. B.~Choi, K.~Choi and Daskalopoulos
\cite{CCDconv} proved convergence to this soliton for noncompact
convex flows asymptotic to $\Omega\times\R$. When
$\partial\Omega$ is of class $C^{1,1}$, they also proved
existence and uniqueness of a compact ancient oval asymptotic
to the same cylinder \cite{CCD}. Theorem~\ref{classification}\,(ii)
extends their result to arbitrary bounded convex domains.

In $\R^3$, B.~Choi, K.~Choi and Noh \cite{CCN} constructed
a $C^{1,1}$ ancient pancake with two flat sides sweeping out
a slab. By Theorem~\ref{classification}\,(ii), this solution
is unique in the given slab up to translations in time and
parallel to the slab. For the mean curvature flow in a fixed
slab, $|t|^{-1}\Omega_t$ can converge to different polytopes
as $t\to-\infty$ \cite{BLT2}. For the Gauss curvature flow,
$|t|^{-1/n}\Omega_t$ always converges to an $n$-dimensional
ball (Proposition~\ref{shape}).

Firey \cite{Firey} introduced the Gauss curvature flow to
model the wearing of stones. Existence and uniqueness were
proved by Tso \cite{Tso} for smooth strictly convex initial
hypersurfaces and by Andrews \cite{And} for general compact
convex initial hypersurfaces in the viscosity sense. Smooth
closed strictly convex hypersurfaces shrink to a point and
converge to a sphere after rescaling
\cite{A99,A97,GN,Choi}. The same convergence holds for the
flow by $K^\alpha$ with $\alpha>1/(n+2)$, by the work of
Andrews, Guan and Ni \cite{AGN} and Brendle, Choi and
Daskalopoulos \cite{BCD}. For the same range of $\alpha$,
Risa and Sinestrari \cite{RS} proved that every smooth closed
strictly convex ancient solution with uniformly pinched
principal curvatures consists of shrinking spheres.

\subsection*{Outline of the proof}

Let $s=-t$ and assume that $x_*=0$.
For almost every $\theta\in S^n$, denote by $X(s,\theta)$ the
unique point on $M_{-s}$ with outer normal $\theta$. Since $K$
is both the speed of the flow and the Jacobian of the Gauss map,
we have
\[
 |E\cap(\Omega_{-s}\setminus\Omega_{-r})|
 =\int_r^s\int_{S^n}\mathbf1_E(X(q,\theta))\dd\theta\dd q
\]
for any Borel set $E\subset\R^{n+1}$ and $0<r<s$. Here $d\theta$
is the usual area element on $S^n$.

Consider the ellipsoid of largest volume in $\Omega_{-s}$. If
the ratio of its longest to its shortest axis stays bounded,
we use the monotonicity of the entropy \cite{Firey,GN,RS} to
prove that $M_t$ is a sphere. Otherwise, the shorter axes may
also tend to infinity, though at a slower rate. To exclude this
possibility, we observe that near the middle of the body the
normals are almost perpendicular to the long axes. Hence they
cover only a small portion of $S^n$. Using the above identity,
we estimate the increase in the volume of the cross section
through the origin as $s$ doubles. Summing these estimates, we
obtain a uniform bound for its volume and hence for its diameter.

The difficulty is that the origin may be close to one end of
the body. Let $P$ be the projection of $\Omega_{-s}$ onto the
span of the long axes. We prove that
\[
 \dist(0,\partial P)\geq c\diam P.
\]
Suppose this estimate fails. Rescaling by the diameter, we
obtain a lower-dimensional flow with the origin on its boundary.
The volumes of the cross sections give rise to a weight $w$ in
the limiting equation. We show that $w^{1/(n+1-k)}$ is concave,
where $k$ is the number of long axes. Using this property and
an argument of Caffarelli \cite{Caf}, we show that a small cap
near the origin can be reflected into the body (see also
\cite{CG}). By comparing the weighted volumes, we prove that
this remains true as the body shrinks to the origin, which is
impossible.

For uniqueness, when $k=1$, both ends approach translating
solitons. The volume determines the sum of their heights up to
an error tending to zero. Hence a single translation suffices
to match both ends. When $k\ge2$, we compare the radii of the
sections parallel to $\R^k$. We prove that if the two solutions
are not translates of each other, the difference in their radii
grows faster than the radii themselves as $s\to\infty$. This
gives a contradiction.

In Section~\ref{classification-sec} we prove part~(i) of
Theorem~\ref{classification} and show that every non-entire
solution sweeps out a cylinder as in part~(ii).
In Section~\ref{cylinders} we construct a solution in each such
cylinder and prove that smooth solutions are strictly convex.
In Section~\ref{unique} we prove uniqueness.

\section{Entire solutions and the swept region}\label{classification-sec}

After a translation we may assume that $x_*=0$. Let $s=-t$ and
$\Omega_0=\{0\}$. Denote by $E_s$ the ellipsoid of largest volume
in $\Omega_{-s}$, by $p_s$ its center and by
$a_1(s)\ge\cdots\ge a_{n+1}(s)$ its semiaxes.

\begin{proposition}\label{round}
If $\inf_{s>0}a_{n+1}(s)/a_1(s)>0$, then
$\Omega_{-s}=\B^{n+1}_{((n+1)s)^{1/(n+1)}}$ for every $s>0$.
For any compact convex ancient solution, the ratio $a_{n+1}(s)/a_1(s)$
is bounded away from zero for $0<s\le1$, and $0\in\intr\Omega_{-s}$
for every $s>0$.
\end{proposition}

Suppose now that $\inf_{s>0}a_{n+1}(s)/a_1(s)=0$. Let $k$ be the largest
integer such that $\inf_{s>0}a_k(s)/a_1(s)>0$. Then $1\le k\le n$ and
for some $c_0>0$,
\begin{equation}\label{axes}
 a_k(s)\ge c_0a_1(s)\quad(s>0),\qquad
 \inf_{s>0}\frac{a_{k+1}(s)}{a_1(s)}=0 .
\end{equation}

\begin{proposition}\label{product}
Suppose that \eqref{axes} holds and put $m=n+1-k$. After a rotation,
$\U=\Omega\times\R^k$ for a bounded convex domain $\Omega\subset\R^m$.
For all large $s$ the projection $\pi$ onto $\R^k$ satisfies
\begin{equation}\label{core}
 \B^k_{c s^{1/k}}\subset\pi\Omega_{-s}\subset\B^k_{C s^{1/k}}.
\end{equation}
\end{proposition}

\begin{proof}[Proof of the dichotomy in Theorem~\ref{classification}]
If $a_1/a_{n+1}$ is bounded, Proposition~\ref{round} gives case~(i).
Otherwise, Proposition~\ref{product} shows that $\U$ is a cylinder
as in~(ii).
\end{proof}

Let $B_r^j$ and $\B_r^j$ denote the open and closed balls of radius
$r$ about the origin in $\R^j$. Write $b_j=|B_1^j|$ and
$c_j=|S^{j-1}|=jb_j$. Let $\sigma$ be the probability area
measure on the unit sphere in the space under consideration.
For a compact convex set $A$ denote its support function by
$h_A(\theta)=\max_{x\in A}x\cdot\theta$. For almost every
$\theta$, the point of $\Omega_{-s}$ with outer normal $\theta$
is unique and equals $X(s,\theta)=Dh_{\Omega_{-s}}(\theta)$.
Set $X=0$ on the exceptional set.

\begin{lemma}\label{weak}
For every $0\le r<s$ and bounded Borel function $\psi$ we have
\begin{equation}\label{flux}
 \int_{\Omega_{-s}\setminus \Omega_{-r}}\psi(x)\dd x
 =c_{n+1}\int_r^s\int_{S^n}\psi(X(q,\theta))\dd\sigma(\theta)\dd q .
\end{equation}
In particular,
\begin{equation}\label{volume}
 |\Omega_{-s}|=c_{n+1} s .
\end{equation}
Also, for $0\le a\le1$,
\begin{equation}\label{concavity}
 (1-a)\Omega_{-s}+a \Omega_{-r}\subset \Omega_{-(1-a)s-ar}.
\end{equation}
\end{lemma}

\begin{proof}
For a smooth strictly convex solution, let $\dd A$ be the area
element of $M_{-q}$. In Gauss coordinates we have
\[
 \dd x=K\dd A\dd q=c_{n+1}\dd\sigma\dd q,
\]
which proves \eqref{flux}.

Fix $T\ge s$ and approximate $A=\Omega_{-T}$ by smooth strictly
convex bodies $A_j$ with
$(1-\epsilon_j)A\subset A_j\subset(1+\epsilon_j)A$,
where $\epsilon_j\to0$. Here we dilate about an interior point of
$A$. Let $\mathcal S_\tau A$ denote the convex body at time $\tau$
under the flow starting from $A$. By the comparison principle
\cite[Theorem 15]{And} and the
scaling law $\mathcal S_\tau(\lambda A)=
\lambda\mathcal S_{\tau/\lambda^{n+1}}A$, the extinction times converge
to zero and the flows converge in Hausdorff distance on compact
subintervals of $[-T,0)$. For each $q\in(0,T]$ the support points
converge for almost every $\theta$. By dominated convergence,
\eqref{flux} holds for $r>0$ and continuous $\psi$, hence for
bounded Borel $\psi$ by equality of measures. Letting $r\downarrow0$,
we obtain \eqref{flux} for $r=0$ and then \eqref{volume} by taking
$\psi=1$.

For the smooth approximations write $h(s)$ for the support
function at time $-s$ in a fixed direction. By Chow's Harnack
inequality \cite{Chow},
\[
 \frac{d}{ds}\big((T-s)^{n/(n+1)}h'(s)\big)\le0 .
\]
Hence for $0<u<v<w<T$,
\[
 \frac{h(v)-h(u)}{v-u}\ge
 \left(\frac{T-w}{T-u}\right)^{n/(n+1)}
 \frac{h(w)-h(v)}{w-v}.
\]
Letting $j\to\infty$ and then $T\to\infty$, we see that
$h_{\Omega_{-s}}(\theta)$ is concave in $s$. This proves
\eqref{concavity}, including $r=0$ by continuity.
\end{proof}

Taking $r=0$ in \eqref{concavity} and using $\Omega_0=\{0\}$, we get
\begin{equation}\label{nest}
 \Omega_{-s}\subset \Omega_{-q}\subset \frac qs \Omega_{-s},\qquad 0<s\le q .
\end{equation}

We compare the normal images as in Bogachev and Kolesnikov
\cite[Theorem 3.4]{BK}.

\begin{lemma}\label{contract}
Let $A_q,B_q$ be two continuous increasing families of convex
bodies on $[r,s]$ satisfying \eqref{flux} with the same positive
constant in place of $c_{n+1}$. Then
\begin{equation}\label{comparison}
 |A_r\setminus B_r|\le |A_s\setminus B_s|.
\end{equation}
In particular, a family satisfying \eqref{flux} is the convex
viscosity flow run in reverse time, with the corresponding
constant change of time.
\end{lemma}

\begin{proof}
Let $c$ be the common constant and let $\tau(x)$ be the first $q$
for which $x\in A_q$. For any bounded Borel function $F$ we have
\begin{equation}\label{entry}
 \int_{A_s\setminus A_r}F(\tau(x),x)\dd x
 =c\int_r^s\int_{S^n}F(q,X_A(q,\theta))\dd\sigma\dd q .
\end{equation}
Indeed, for $F=\mathbf1_{(a,b]}(q)\mathbf1_E(x)$, $r\le a<b\le s$,
this is \eqref{flux} on $[a,b]$. The general case follows by
uniqueness of measures. The same identity holds for $B_q$.

Outside the union of the boundaries of $A_q,B_q$ at rational times
and at $r,s$, a point entering either family before $q$ lies in its
interior at $q$. Points entering both at the same time do not
contribute to the difference. Thus by \eqref{entry},
\begin{align*}
 |A_s\setminus B_s|-|A_r\setminus B_r|
 &=c\int_r^s\sigma\{\theta:X_A(q,\theta)\notin B_q\}\dd q\\
 &\quad-c\int_r^s\sigma\{\theta:X_B(q,\theta)\in\intr A_q\}\dd q .
\end{align*}
The right hand side is nonnegative, since
\[
 X_B(q,\theta)\in\intr A_q
 \ \Longrightarrow\ h_{B_q}(\theta)<h_{A_q}(\theta)
 \ \Longrightarrow\ X_A(q,\theta)\notin B_q .
\]
For the last assertion take $B_q=\mathcal S_{c(s-q)/c_{n+1}}A_s$
and apply \eqref{comparison} in both orders.
\end{proof}

\subsection{Entropy and spherical rigidity}
By John's theorem \cite{John},
\begin{equation}\label{john}
 E_s\subset \Omega_{-s}\subset p_s+(n+1)(E_s-p_s).
\end{equation}
Hence, at fixed volume, $a_1/a_{n+1}$ is bounded if and only if the
diameter is bounded. We use Firey's entropy \cite{Firey} in the
form of Guan and Ni \cite{GN}. See also Chow \cite{Chow} and
Hamilton \cite{Ham}.

\begin{proof}[Proof of Proposition~\ref{round}]
Let $R=((n+1)s)^{1/(n+1)}$, $\rho=-\log R$, and
$\widetilde\Omega_\rho=R^{-1}\Omega_{-s}$, so $|\widetilde\Omega_\rho|=b_{n+1}$.
Let $H$ be its support function. Define
\[
 E(\rho)=\max_{p\in\intr\widetilde\Omega_\rho}
 \int_{S^n}\log(H(\theta,\rho)-p\cdot\theta)\dd\sigma(\theta).
\]
By \cite{GN,AGN}, $E\ge0$ with equality only for balls. The unique
maximizer stays uniformly away from the boundary when
$D=\diam\widetilde\Omega_\rho$ is bounded
\cite[Lemmas 2.5, 4.3 and 4.4]{AGN}. Hence $E$ is continuous
under Hausdorff convergence. We have
\begin{equation}\label{ediam}
 \log(D/2)+\int_{S^n}\log|\theta_1|\dd\sigma\le E\le\log D .
\end{equation}
For the lower bound take $p$ at the midpoint of a diameter parallel
to $e_1$. Then $H-p\cdot\theta\ge (D/2)|\theta_1|$. If $p$ lies on
the boundary, approach it along a segment from an interior point.

For a smooth strictly convex solution denote the maximizing point
by $p$ and the rescaled curvature by $K$. The Hessian of the
integral in $p$ is negative definite, so $p$ depends smoothly on
$\rho$. Setting $h=H-p\cdot\theta$, we have
\[
 H_\rho=H-K,\qquad \int\frac{\theta}{h}\dd\sigma=0,\qquad
 \int\frac hK\dd\sigma=1 .
\]
Differentiating the entropy and using these identities as in
\cite{RS}, we obtain
\begin{equation}\label{dissip}
 -E'(\rho)=\int_{S^n}\left(\frac K h-1\right)\dd\sigma
 =\int_{S^n}\frac{(K-h)^2}{Kh}\dd\sigma .
\end{equation}
Approximating on finite time intervals as in Lemma~\ref{weak},
we may take the initial volumes equal and hence the extinction
times equal by \eqref{volume}. By continuity, $E$ is nonincreasing
also for viscosity solutions. In particular, by \eqref{ediam} and
\eqref{john}, $D$ and $a_1/a_{n+1}$ are bounded near extinction.

We claim that any finite limit of $E$ as $\rho\to\pm\infty$ is
zero. Suppose $E\to a<\infty$. On $[j,2j]$ or $[-2j,-j]$, respectively,
choose a smooth approximation with entropy errors less than $1/j$
at the endpoints. By monotonicity and the mean value theorem, at
some time in each interval we have
\[
 E\to a,\qquad -E'\to0,\qquad C^{-1}\le h\le C .
\]
The bounds for $h$ follow from \eqref{ediam} and the distance of
$p$ from the boundary. Passing to a subsequence, we may assume that
$h\to h_\infty$ uniformly. By \eqref{dissip} and Cauchy--Schwarz,
\[
 \int\left|\frac h K-1\right|\dd\sigma
 \le\left(\int\frac h K\dd\sigma\right)^{1/2}(-E')^{1/2}\to0 .
\]
Hence $K^{-1}\to h_\infty^{-1}$ in $L^1(\dd\sigma)$. By weak
continuity of the surface area measure \cite{Schneider}, the limit
body has surface area measure $c_{n+1} h_\infty^{-1}\dd\sigma$.

For $n\ge2$, since $1/h_\infty$ is positive and Lipschitz, by
Caffarelli's regularity theorem for the Minkowski problem
\cite[Theorem 9.2.6]{BFR}, we have $h_\infty\in C^{2,\alpha}$ for
$0<\alpha<1$ and
\[
 \det(\nabla^2_{S^n}h_\infty+h_\infty I)=1/h_\infty .
\]
By convexity and the positivity of the determinant, the matrix on
the left is positive definite. By elliptic regularity, $h_\infty$
is smooth. Since $K=h_\infty$, the limit is the unit ball by
Brendle, Choi and Daskalopoulos \cite{BCD}. For $n=1$, smoothness
follows from $h_\infty''+h_\infty=1/h_\infty$ and the same conclusion
holds by Gage and Hamilton \cite{GH}. Thus $a=0$.

In particular, $E\to0$ at extinction. By compactness and the equality
case of the entropy inequality, every subsequential limit of
$\widetilde\Omega_\rho$ is a unit ball. Its center is the origin.
Indeed, comparing with a shrinking ball for the remaining time $1/(n+1)$,
we have
\[
 \widetilde\Omega_\rho\subset\B_{1+\epsilon}(p)
 \quad\Longrightarrow\quad |p|^{n+1}\le (1+\epsilon)^{n+1}-1 .
\]
Hence $0\in\intr\Omega_{-s}$ first for small $s$ and then for all
$s>0$ by nesting.

If $a_1/a_{n+1}$ is bounded for all $s>0$, then $E$ is bounded by
\eqref{john} and \eqref{ediam}. Since $E$ is nonincreasing and tends
to zero at both ends, $E\equiv0$. Hence $\Omega_{-s}$ is a ball
centered at the extinction point.
\end{proof}

\subsection{Bounded transverse sections and the cylinder}
Assume \eqref{axes}. Since the principal axes of $E_s$ may vary
with $s$, we estimate the volume of a section by a fixed plane.

Write $(z,y)\in\R^k\times\R^m$, $m=n+1-k$, and let
\[
 Q_s=\{z:(z,y)\in\Omega_{-s}\text{ for some }y\},\qquad L(s)=\diam Q_s .
\]
For the section at $z=0$ we need a lower bound for
$\dist(0,\partial Q_s)$ which is uniform in the choice of coordinates.

\begin{proposition}\label{projection}
Under the assumption \eqref{axes}, there exist $c>0$ and
$\epsilon_0>0$ with the following property. Suppose that for some
$s>0$, $W>0$ and a linear map $T:\R^k\to\R^m$ with $\|T\|\le1$,
\begin{equation}\label{tube}
 |y-Tz|\le W\quad\text{for }(z,y)\in \Omega_{-s},\qquad
 \epsilon=\frac{W}{L(s)}\le\epsilon_0 .
\end{equation}
Then
\begin{equation}\label{disk}
 B_{cL(s)}\subset Q_s .
\end{equation}
The constants are independent of $s$, $T$, $W$ and the choice of
coordinates.
\end{proposition}

We postpone the proof of Proposition~\ref{projection}.

\begin{proof}[Proof of Proposition~\ref{product}]
Write $S_s(z)=\{y:(z,y)\in\Omega_{-s}\}$ and $A(s)=|S_s(0)|$.
We first estimate how much a section can grow from $s$ to $r$,
where $s<r\le2s$. Suppose that for some $L,c>0$ and a linear map $T$,
\[
 B_{cL}(z_0)\subset Q_s,\qquad |y-Tz|\le W\quad\text{in }\Omega_{-r}.
\]
For $s\le q\le r$ and $0<h=|z-z_0|<cL$, convexity gives
\begin{equation}\label{fibers}
 (1-h/(cL))^m|S_q(z_0)|\le |S_q(z)|
 \le (1+h/(cL))^m|S_q(z_0)|.
\end{equation}
Indeed, join $S_q(z_0)$ to a point over $z_0+cL(z-z_0)/h$
for the lower bound, and $S_q(z)$ to a point over
$z_0-cL(z-z_0)/h$ for the upper bound. The latter holds also
for $h\ge cL$.

Let $(z,y)$ be a support point at time $-q$ with $|z-z_0|\le\delta L$,
$0<\delta<c/2$, and normal $\theta=(\theta_1,\theta_2)$. Set
$p=\theta_1+T^t\theta_2$. If $p\ne0$, compare with a point $(z',y')$
over $z'=z_0+cLp/|p|$. Then
\[
 (c-\delta)L|p|\le p\cdot(z'-z)
 \le\theta_2\cdot\big((y-Tz)-(y'-Tz')\big)\le2W .
\]
Thus the projection of $\theta$ onto the graph of $T$ has length
at most $CW/L$, since $\theta\cdot(v,Tv)=p\cdot v$. These normals
have spherical measure at most $C(W/L)^k$. By \eqref{flux},
\[
 \int_{B_{\delta L}(z_0)}(|S_r(z)|-|S_s(z)|)\dd z
 \le Cs(W/L)^k .
\]
Using \eqref{fibers} at $r$ and $s$, respectively, we obtain
\begin{equation}\label{increase}
 |S_r(z_0)|-|S_s(z_0)|
 \le C\delta |S_s(z_0)|+\frac{Cs}{(\delta L)^k}(W/L)^k .
\end{equation}

Choose $s_0$ with $a_{k+1}(s_0)/a_1(s_0)$ sufficiently small and
take the first $k$ axes of $E_{s_0}$ parallel to the $z$-plane.
By \eqref{john} and $0\in\Omega_{-s_0}$,
\[
 |y|\le W_0:=2(n+1)a_{k+1}(s_0)\quad\text{in }\Omega_{-s_0},
 \qquad L_0:=L(s_0)\ge2a_1(s_0).
\]
Hence $B_{cL_0}\subset Q_{s_0}$ by Proposition~\ref{projection}
with $T=0$.

Suppose $s\ge s_0$ and $A(s)\le2A(s_0)$. Then
$\diam S_s(0)\le4m W_0$. Indeed, let $M$ be the largest area of a
section of $S_s(0)$ perpendicular to a diameter. Joining this section
to the two endpoints and using $S_{s_0}(0)\subset S_s(0)$, we get
\[
 \frac{M}{m}\diam S_s(0)\le A(s)\le2A(s_0)\le4W_0 M .
\]
For $m=1$ the assertion is immediate.

Put $L=L(s)$. For each coordinate $y_i$, the function
$\max_{y\in S_s(z)}y_i$ is concave on $Q_s$. Taking supporting
planes at zero we obtain a linear map $T_s$ such that
\[
 y_i-(T_sz)_i\le 4mW_0\quad\text{in }\Omega_{-s},\qquad
 \|T_s\|\le CW_0/L_0 .
\]
The second bound follows by testing the first on $\Omega_{-s_0}$
over $B_{cL_0}$. For $(z,y)\in\Omega_{-s}$ with $z\ne0$, take
$y_0\in S_{s_0}(-cL_0z/|z|)$. Then
\[
 \frac{cL_0 y+|z|y_0}{cL_0+|z|}\in S_s(0),\qquad
 |y|\le CW_0(1+|z|/L_0).
\]
Thus $|y|/L\le CW_0/L_0$ and
Proposition~\ref{projection} with $T=0$ gives $B_{cL}\subset Q_s$.
We may now choose $(-cz,y')\in\Omega_{-s}$ for $|z|\le L$.
Since $(cy+y')/(1+c)\in S_s(0)$ and $y'_i+c(T_sz)_i\le4mW_0$,
we get $y_i-(T_sz)_i\ge-CW_0$. Hence
\begin{equation}\label{globaltube}
 |y-T_sz|\le CW_0\qquad\text{in }\Omega_{-s}.
\end{equation}

Integrating \eqref{fibers} with $z_0=0$ and using \eqref{volume},
we get $cL^k A(s)\le c_{n+1} s\le CL^k A(s)$. In particular,
$L\ge c(s/s_0)^{1/k}L_0$. By \eqref{nest}, \eqref{globaltube}
holds with twice the constant in $\Omega_{-2s}$. Taking
$\delta=(W_0/L)^{k/(k+1)}$ in \eqref{increase} gives
\[
 \frac{A(2s)}{A(s)}\le 1+C(W_0/L)^{k/(k+1)} .
\]
If $A(2^is_0)\le2A(s_0)$ for $0\le i\le j$, it follows that
\[
 \log\frac{A(2^{j+1}s_0)}{A(s_0)}
 \le C(W_0/L_0)^{k/(k+1)}\sum_{i=0}^j2^{-i/(k+1)}<\log 2
\]
for $W_0/L_0$ sufficiently small. Thus $A(s)\le2A(s_0)$ for
all $s\ge s_0$ by induction and nesting.

We have proved that $B_{cL(s)}\subset Q_s$ and
$L(s)\asymp s^{1/k}$ for $s\ge s_0$. Along a sequence tending to
infinity let $T_s\to T$. By nesting, $|y-Tz|\le CW_0$ throughout
$\U$. Let $H$ be the graph of $T$. For any unit vector $e\in H$,
the $z$-coordinate of $cL(s)e$ belongs to $Q_s$. Hence there is
$x_s\in\Omega_{-s}$ with $|x_s-cL(s)e|\le CW_0$. Thus
$cL(s)-CW_0\le h_{\Omega_{-s}}(e)\le C(L(s)+W_0)$, proving
\eqref{core}. For $x\in\overline\U$
and $a>0$, convexity gives
\[
 x+ae=\lim_{s\to\infty}
 \left[\left(1-\frac a{cL(s)}\right)x+\frac a{cL(s)}x_s\right]
 \in\overline\U .
\]
Thus $\U+H=\U$ by taking interiors. Since the projection onto
$H^\perp$ is bounded, the proposition follows.
\end{proof}

\subsection{The limit after rescaling by the diameter}
To prove Proposition~\ref{projection}, consider any sequence $s_i$
such that $a_{k+1}(s_i)/a_1(s_i)\to0$. Let $\ell_i=\diam\Omega_{-s_i}$.
For $0<r<q$, by \eqref{nest},
\[
 0\le h_{\Omega_{-s_iq}}(\theta)-h_{\Omega_{-s_ir}}(\theta)
 \le\frac{q-r}{r}h_{\Omega_{-s_ir}}(\theta).
\]
Thus the support functions of $\ell_i^{-1}\Omega_{-s_iq}$
are locally uniformly bounded and equicontinuous in $(\theta,q)$.
After rotations and passage to a subsequence, we have
\begin{equation}\label{limit}
 \frac{1}{\ell_i}\Omega_{-s_iq}\longrightarrow P_q
\end{equation}
in the Hausdorff distance, locally uniformly in $q>0$.

By \eqref{axes} and \eqref{john}, $P_1$ spans a $k$-plane $V$.
By \eqref{nest}, $0\in P_q\subset V$ for all $q>0$. We identify
$V$ with $\R^k$ and take interiors and boundaries relative to $V$.
Both \eqref{concavity} and \eqref{nest} hold for $P_q$. Moreover,
$P_q$ contains a ball of radius $c\diam P_q$, since $E_{s_iq}$
contains a $k$-disk of radius $a_k(s_iq)\ge c\diam\Omega_{-s_iq}$.

It suffices to prove that for every limit in \eqref{limit},
\begin{equation}\label{interior}
 0\in\intr P_1 .
\end{equation}
Indeed, if \eqref{disk} fails, we can choose coordinates and
$s_i,W_i,T_i$ as in \eqref{tube} such that $T_i\to T$ and
\[
 \frac{W_i}{L(s_i)}\to0,\qquad
 \frac{\dist(0,\partial Q_{s_i})}{L(s_i)}\to0 .
\]
Since $L(s_i)\le\ell_i\le2L(s_i)+2W_i$, every subsequential limit
of $\ell_i^{-1}\Omega_{-s_i}$ lies in the graph of $T$. Thus
$a_{k+1}(s_i)/a_1(s_i)\to0$, for otherwise such a limit would contain
a $(k+1)$-disk by \eqref{john}. In \eqref{limit}, $V$ is therefore
the graph of $T$. By \eqref{interior} the projection of $P_1$ onto
the $z$-plane contains a neighborhood of zero. By uniform convergence
of the support functions, $\ell_i^{-1}Q_{s_i}$ contains a fixed ball
about zero for large $i$, a contradiction.

Since $P_q$ has zero $(n+1)$-dimensional volume, we rescale the
sections perpendicular to $V$ before passing to the limit in
\eqref{flux}. Let
\[
 D=\overline{\bigcup_{q>0}P_q},\qquad U=\intr D .
\]
For almost every $\omega\in S^{k-1}$ let
$Y(q,\omega)=Dh_{P_q}(\omega)$, and set $Y=0$ elsewhere.

\begin{lemma}\label{density}
There exists a positive function $w$ in $U$ such that $w^{1/m}$ is
concave and
\begin{equation}\label{mass}
 \int_{P_q}w(x)\dd x=q,\qquad q>0,
\end{equation}
where we set $w=0$ outside $U$. Moreover, for $0<r<s$ and any
bounded Borel function $\varphi$,
\begin{equation}\label{weighted}
 \int_{P_s\setminus P_r}\varphi(x)w(x)\dd x
 =\int_r^s\int_{S^{k-1}}\varphi(Y(q,\omega))\dd\sigma(\omega)\dd q .
\end{equation}
In particular, $P_q$ shrinks to the origin as $q\to0$ and
$\diam P_q\to\infty$ as $q\to\infty$.
\end{lemma}

\begin{proof}
After rotations tending to the identity, we may assume that the
first $k$ axes of $E_{s_i}$ are parallel to $V$. In principal
coordinates $x=(z,y)\in V\times V^\perp$ let
\[
 A_i x=\left(\frac z{\ell_i},\frac{y_1}{a_{k+1}(s_i)},\ldots,
                          \frac{y_m}{a_{n+1}(s_i)}\right).
\]
By \eqref{john} and \eqref{axes}, $A_i\Omega_{-s_i}$ has bounded
diameter and contains a ball of fixed positive radius. As in
\eqref{limit}, passing to a subsequence we have
\[
 A_i \Omega_{-s_iq}\longrightarrow F_q,\qquad q>0 ,
\]
locally uniformly in $q$. By \eqref{nest}, $F_q$ has nonempty
interior in $\R^{n+1}$. Its projection onto $V$ is $P_q$, and by
\eqref{volume}, $|F_q|=q|F_1|$.

For $z\in V$, let
\[
 w_q(z)=\frac{|\{y:(z,y)\in F_q\}|}{|F_1|},
\]
where the volume in the numerator is taken in $\R^m$.
Then $\int_{P_q}w_q\dd z=q$. By the Brunn--Minkowski inequality,
$w_q^{1/m}$ is positive and concave in $\intr P_q$.
We next show that
\begin{equation}\label{weight-agree}
 w_s=w_r\quad\text{in }\intr P_r\quad\text{if }0<r<s .
\end{equation}

Let $\pi$ be the orthogonal projection onto $V$. For any bounded
continuous function $\varphi$ on $V$, by a change of variables,
\begin{align*}
 \lim_{i\to\infty}\frac{1}{c_{n+1} s_i}
   \int_{\Omega_{-s_iq}}\varphi\left(\frac{\pi x}{\ell_i}\right)\dd x
 &=\lim_{i\to\infty}\frac{1}{|A_i\Omega_{-s_i}|}
   \int_{A_i\Omega_{-s_iq}}\varphi(\pi x)\dd x\\
 &=\int_V\varphi(z)w_q(z)\dd z .
\end{align*}
For almost every $\theta\in S^n$ we have $\pi\theta\ne0$ and
\[
 \lim_{i\to\infty}\frac{X(s_iq,\theta)}{\ell_i}
 =Y\left(q,\frac{\pi\theta}{|\pi\theta|}\right).
\]
Indeed, every limit point maximizes $x\cdot\pi\theta$ on $P_q$.
By rotational invariance $\pi\theta/|\pi\theta|$ is uniformly
distributed on $S^{k-1}$, so the maximizer is unique almost everywhere.

Applying \eqref{flux} between $s_ir$ and $s_is$ and using dominated
convergence, we obtain
\begin{equation}\label{weight-difference}
 \int_V\varphi(w_s-w_r)\dd x
 =\int_r^s\int_{S^{k-1}}\varphi(Y(q,\omega))\dd\sigma(\omega)\dd q .
\end{equation}
For $\varphi\in C_c(\intr P_r)$ the right hand side vanishes, since
$Y(q,\omega)\in\partial P_q$ almost everywhere and $P_r\subset P_q$.
By continuity of $w_r$ and $w_s$ in $\intr P_r$, we obtain
\eqref{weight-agree}.

By nesting, $U=\bigcup_{q>0}\intr P_q$. Indeed, each point of $U$
lies inside a simplex with vertices in $\bigcup_{q>0}P_q$, and all
these vertices belong to some $P_q$. Define $w=w_q$ in $\intr P_q$.
By \eqref{weight-agree}, $w$ is well defined and $w^{1/m}$ is
concave in $U$. Since $|\partial P_q|=0$, we obtain \eqref{mass}
and, by \eqref{weight-difference}, \eqref{weighted}. The latter
extends to bounded Borel functions by equality of measures.

Since $w^{1/m}$ is bounded above by a supporting affine function,
$w$ is bounded on bounded sets. Hence $\diam P_q\to\infty$ as
$q\to\infty$ by \eqref{mass}.
If $\diam P_q$ did not tend to zero as $q\to0$, the inscribed balls
of radius $c\diam P_q$ would, in the limit, give a ball of positive
radius in $\bigcap_{q>0}P_q$. This contradicts \eqref{mass}, since
$w$ is positive in the interior of this ball.
\end{proof}

Suppose $0\in\partial P_1$. By \eqref{nest}, any supporting plane
of $P_1$ at zero supports every $P_q$. For the reflection argument
we need $w$ to be nondecreasing in the direction of reflection.
We first show that we may choose a limit in \eqref{limit} for which
$D$ is a convex cone.

After rotations take $V=\R^k$ for all these limits. Among the
limits with $0\in\partial P_1$, choose one minimizing
\[
 \int_D e^{-|x|^2}\dd x .
\]
Indeed, by \eqref{nest} and $\diam P_1=1$, a minimizing sequence
has a subsequence converging locally uniformly for $q>0$. Its limit
is again of the form \eqref{limit}. For the $i$th family choose a
rescaling of the original flow with Hausdorff error less than $1/i$
on $[1/i,i]$ and $a_{k+1}/a_1<1/i$ at the rescaling time.
A supporting plane at zero passes to the limit, and the limiting
$P_1$ contains a ball of fixed positive radius. Each point of
$\intr D$ lies in some $\intr P_q$ and hence in the corresponding
sets of the sequence for all large indices. Since $|\partial D|=0$,
Fatou's lemma gives the minimum.

By Lemma~\ref{density} choose $r$ with $R=\diam P_r>1$. Then
$P_{rq}/R$ is another such limit. Indeed, replace $s_i$ by $rs_i$
in \eqref{limit} and use $\diam\Omega_{-rs_i}/\ell_i\to R$.
The ratio $a_{k+1}(rs_i)/a_1(rs_i)$ tends to zero by \eqref{john},
since $P_r$ has dimension $k$. As $0\in\partial P_r$ and
$D/R\subset D$, minimality gives $D/R=D$ by convexity and
closedness. Iterating this equality shows that $D$ is a cone.

Let $H=D\cap(-D)$. For $x\in U$ and
$v\in D$, $w^{1/m}(x+tv)$ is positive and concave for $0\le t<\infty$,
hence nondecreasing. Applying this to $v$ and $-v$ for $v\in H$, we have
\begin{equation}\label{lines}
 w(x+v)=w(x),\qquad x\in V,\quad v\in H ,
\end{equation}
where we recall that $w=0$ outside $U$.

For $x\in U$ let
\[
 u(x)=\inf\{q>0:x\in P_q\}.
\]
By Lemma~\ref{density}, $0<u<\infty$ in $U$. By \eqref{concavity},
$u$ is convex. Since $P_q$ depends continuously on $q$, we have
$P_q\cap U=\{x\in U:u(x)\le q\}$. Moreover,
\begin{equation}\label{level}
 \partial P_q\cap U=\{x\in U:u(x)=q\}.
\end{equation}
Indeed, if $x\in\intr P_q$, then $(1+t)x\in P_q$ for some $t>0$.
By \eqref{nest}, $P_q/(1+t)\subset P_{q/(1+t)}$.
Thus $u(x)\le q/(1+t)<q$. Conversely, if $u(x)<q$,
then $x\in\intr P_q$ by continuity of $u$ in $U$.

Since $u(tx)\le tu(x)$ for $0<t<1$, at every point of
differentiability of $u$ we have
\begin{equation}\label{radial}
 x\cdot Du(x)\ge u(x)>0 .
\end{equation}
At such a point $\nu(x)=Du(x)/|Du(x)|$ is the unique outer unit
normal to $P_{u(x)}$. In fact, if $v\cdot Du(x)<0$, then
$x+tv\in\intr P_{u(x)}$ for all sufficiently small $t>0$.

As in \eqref{entry}, for every nonnegative Borel function $F$, we have
\begin{equation}\label{joint}
 \int_0^\infty\int_{S^{k-1}}F(q,Y(q,\omega))\dd\sigma(\omega)\dd q
 =\int_U F(u(x),x)w(x)\dd x .
\end{equation}
Indeed, letting $r\downarrow0$ and $s\to\infty$ in \eqref{weighted}
for $\varphi\ge0$, we see that $Y(q,\omega)\in U$ almost everywhere.
By \eqref{level}, $u(Y(q,\omega))=q$. Taking $\varphi(x)=F(u(x),x)$
in $U$ and zero elsewhere, we obtain \eqref{joint} by truncation.

\subsection{The choice of a reflecting plane}
We seek a plane $x\cdot e=\lambda$, $\lambda>0$, such that the
reflection of $P_T\cap\{x\cdot e<\lambda\}$ lies in $P_T$ for some
$T>0$. Choose a unit vector $e\in U\cap H^\perp$ such that
\begin{equation}\label{axis}
 x\cdot e\ge0\quad\text{in }D,\qquad
 D\cap\{x:x\cdot e=0\}=H .
\end{equation}
Indeed, $D\cap H^\perp$ contains no line. Hence the convex hull of its unit vectors does
not contain zero. Let $p$ be the point in this convex hull closest
to zero. Then $p\cdot v\ge |p|^2>0$ for each of these unit vectors
$v$. Moving $p$ slightly into the interior of $D\cap H^\perp$
relative to $H^\perp$ and dividing by its length, we obtain $e$.
Here we used $D=H+(D\cap H^\perp)$.

Since $e\in U$, there exists $\rho>0$ such that
\begin{equation}\label{ball}
 \overline B_\rho(e)\subset P_q
\end{equation}
for all large $q$. To choose $\lambda$, we prove that for almost
every such $q$ and every unit vector $\omega$,
\begin{equation}\label{positive-height}
 x\cdot\omega=h_{P_q}(\omega),\quad x\in P_q,\quad
 \omega\cdot e\ge0\quad\Longrightarrow\quad x\cdot e>0 .
\end{equation}

If $H=\{0\}$, the only point of $P_q$ with $x\cdot e=0$ is zero
by \eqref{axis}. Since $h_{P_q}(\omega)\ge\rho$ for $\omega\cdot e\ge0$
by \eqref{ball}, we have \eqref{positive-height}.

Suppose $H\ne\{0\}$. A point violating \eqref{positive-height} must
be of the form $x=Rl$ with $R>0$ and $l\in H$ a unit vector.
In this case $h_{P_q}(l+p)\ge R$ for $p\in l^\perp$, with equality
along a ray. We exclude this possibility by adapting Caffarelli's
localization argument \cite{Caf} to the weight $w$.

We write $\partial G$ for the subdifferential of a convex function
and $\partial G(E)=\bigcup_{p\in E}\partial G(p)$.
For a unit vector $l\in H$, let
\[
 G(p)=h_{P_q}(l+p),\qquad p\in l^\perp .
\]
We claim that for almost every $q>0$, every such $l$ and every
$M>0$, there exists $C>0$ such that
\begin{equation}\label{weightedMA}
 \frac1C|E|\le\int_{\partial G(E)}w(y)\dd y\le C|E|
\end{equation}
for every compact set $E\subset\overline B_M$ in $l^\perp$.
Here the volumes and the integral are taken in $l^\perp$.

By \eqref{joint}, $u$ is differentiable at $Y(q,\omega)$ and
$\nu(Y(q,\omega))=\omega$ for almost every $(q,\omega)$. We first
show that for almost every $q>0$,
\begin{equation}\label{coarea}
 \int_{S^{k-1}} f(Y(q,\omega),\omega)\dd\sigma(\omega)
 =\int_{\partial P_q\cap U} f(x,\nu(x))\frac{w(x)}{|Du(x)|}\dd A
\end{equation}
for all bounded Borel functions $f$, where $dA$ is the area element
of $\partial P_q$.

Indeed, apply \eqref{joint} with $F(q,x)=\psi(q)f(x,\nu(x))$,
$\psi\in C_c(0,\infty)$. By \eqref{level}, \eqref{radial} and the
coarea formula for $u$, the two sides of \eqref{coarea} agree after
integration against $\psi$. By the same formula the set where $u$
is not differentiable has area zero on almost every level. Taking
a countable family of continuous functions determining measures on
$V\times S^{k-1}$, we obtain \eqref{coarea} for all bounded Borel
$f$ outside a single null set of times, independent of $l$.

Fix such a $q$ and a unit vector $l\in H$. For $p\in\overline B_M$
in $l^\perp$ let $\omega(p)=(l+p)/|l+p|$. At a differentiability
point $x\in\partial P_q\cap U$ of $u$ with $\nu(x)=\omega(p)$,
by \eqref{radial} we have
\[
 |Du(x)|\ge\frac q{\diam P_q}.
\]
Since $\nu(x)\cdot l\ge (1+M^2)^{-1/2}$, we can fix $R$ so large
that $(e+Rl-x)\cdot\nu(x)\ge1$ for all such $x$. As $e+Rl\in U$,
by convexity of $u$,
\[
 |Du(x)|\le Du(x)\cdot(e+Rl-x)\le u(e+Rl)-q .
\]

Let $\pi$ be the projection onto $l^\perp$. Since
$G(p)=\max_{x\in P_q}(x\cdot l+p\cdot\pi x)$ and the maximizing
points form a convex set, we have
\[
 \partial G(p)=\{\pi x:x\in P_q,\ x\cdot(l+p)=G(p)\}.
\]
Let $Z$ be the union of the corresponding faces for $p\in E$.
Since $\omega(p)\cdot l>0$, each point of $Z$ is the upper endpoint
of a segment parallel to $l$. Hence $\pi$ is one-to-one on $Z$.

By \eqref{lines}, $w(\pi x)=w(x)$. The Jacobian of the projection
on $Z\cap U$ is $\nu(x)\cdot l$ almost everywhere. By the area
formula,
\[
 \int_{\partial G(E)}w(y)\dd y
 =\int_{Z\cap U}w(x)\,\nu(x)\cdot l\dd A .
\]
Here points outside $U$ contribute zero and the exceptional set
in $U$ has projection of measure zero. On the other hand, by
\eqref{coarea},
\[
 \int_{Z\cap U}\frac{w(x)}{|Du(x)|}\dd A
 =\int_{\omega(E)}\dd\sigma
 =\frac1{|S^{k-1}|}\int_E\frac{\dd p}{(1+|p|^2)^{k/2}}.
\]
Since $1/C\le |Du|\le C$ and $\nu\cdot l\ge(1+M^2)^{-1/2}$,
\eqref{weightedMA} follows.

Fix $q$ satisfying \eqref{ball} and \eqref{weightedMA} for all
unit vectors $l\in H$. Suppose \eqref{positive-height} fails at
$x=Rl$ with outer normal $\omega$. By \eqref{ball},
$R\omega\cdot l=h_{P_q}(\omega)\ge\rho$, so $\omega\cdot l>0$.

With $G(p)=h_{P_q}(l+p)$ as above, put $g=G-R$. Since
$x\cdot(l+p)=R$ for every $p\in l^\perp$, we have $g\ge0$ and
\[
 g\left(\frac{\omega}{\omega\cdot l}-l\right)=0 .
\]
Moreover, if $g(p)=0$, then $g(p-te)=0$ for all $t\ge0$. Indeed,
$y\cdot e\ge0$ for all $y\in P_q$ and $x\cdot e=0$.

By \eqref{ball} and $e\cdot l=0$, we have
\begin{equation}\label{height}
 g(p)\ge p\cdot e+\rho|l+p|-R .
\end{equation}
In particular, the zeros of $g$ in each half-space $p\cdot e\ge a$
form a compact set. Choose a zero $p_*$ maximizing $p\cdot e$ and
let $b=p_*\cdot e$. For small $\delta>0$ let
\[
 S_\delta=\{p:g(p)<\delta(1+p\cdot e-b)\}.
\]
Then $p_*\in S_\delta$ and $p\cdot e>b-1$ in $S_\delta$.
By \eqref{height}, all these sections lie in a fixed ball. Since
$g(p_*-te)=0$ for $t\ge0$, we have
\[
 \inf_{S_\delta}p\cdot e=b-1,\qquad
 \lim_{\delta\to0}\sup_{S_\delta}p\cdot e=b ,
\]
where the second assertion follows by compactness and the choice
of $p_*$.

Let $N=k-1$. By John's theorem, there is an affine change of variables
$p=Az+p_0$ under which $S_\delta$ becomes a set $S$ satisfying
$B_1\subset S\subset B_N$. Let
\[
 v(z)=\frac{g(Az+p_0)}{\delta}-(1+(Az+p_0)\cdot e-b)
\]
and let $z_*$ correspond to $p_*$. For small $\delta$,
\[
 v=0\ \text{on }\partial S,\qquad -2\le v<0\ \text{in }S,
 \qquad v(z_*)=-1 .
\]
The ratio of the distance from $p_*$ to the upper supporting plane
normal to $e$ to the width of $S_\delta$ in this direction is
unchanged under the affine map. Since $\diam S\le2N$, we have
\[
 d_*:=\dist(z_*,\partial S)\le 2N\frac{\sup_{S_\delta}p\cdot e-b}
                    {\sup_{S_\delta}p\cdot e-\inf_{S_\delta}p\cdot e}
 \longrightarrow0 .
\]

On the other hand, we show that $d_*\ge c>0$ by \eqref{weightedMA}.
Since
\[
 \partial v(z)=\frac{A^t}{\delta}
             \big(\partial G(Az+p_0)-\delta e\big),
\]
setting $\widetilde w(y)=w(\delta e+\delta(A^t)^{-1}y)$, we obtain
\begin{equation}\label{rescaled}
 \frac{\Lambda}{C}|E|\le
 \int_{\partial v(E)}\widetilde w(y)\dd y\le C\Lambda|E|,
 \qquad \Lambda=\frac{|\det A|^2}{\delta^N},
\end{equation}
for every compact $E\subset S$. Here $C$ is independent of $\delta$,
since all $S_\delta$ lie in a fixed ball. By exhaustion, the upper
bound holds also for $E=S$.

Let
\[
 Q=\{y:\sup_{z\in S}y\cdot(z-z_*)<1\}.
\]
If $y\in Q$, the function $v(z)-y\cdot(z-z_*)$ is greater than
$-1$ on $\partial S$ and equals $-1$ at $z_*$. Thus its minimum
is attained in $S$ and $y\in\partial v(S)$. Moreover,
\begin{equation}\label{polar}
 B_{1/(2N)}\subset Q,\qquad |Q|\ge \frac{c}{d_*}.
\end{equation}
Indeed, $\diam S\le2N$. If $\xi$ is the outer unit normal of a
supporting plane nearest to $z_*$, then $\xi/(2d_*)\in Q$. Thus
$Q$ contains the convex hull of this point and $B_{1/(2N)}$, which
proves \eqref{polar}.

Since $l\in H$, the projection of $P_q$ onto $l^\perp$ lies in
$D\cap l^\perp$. Thus $\partial G(p)\subset D\cap l^\perp$ and
$\partial v(S)\subset\overline{\{\widetilde w>0\}}$. As $Q$ is open
and $\{\widetilde w>0\}$ is convex, $\widetilde w>0$ in $Q$.

For $y\in\partial v(\overline B_{1/2})$, we have $|y|\le4$, since
$-2\le v\le0$ in $B_1$. Hence $-y/(16N)\in Q$. If $\widetilde w(y)>0$,
applying the concavity of $\widetilde w^{1/m}$ on the segment from
$y$ to $-y/(16N)$, we have
\[
 \widetilde w(0)^{1/m}\ge\frac1{16N+1}\widetilde w(y)^{1/m}.
\]
Consequently, by \eqref{rescaled},
\[
 c\Lambda\le\int_{\partial v(\overline B_{1/2})}\widetilde w(y)\dd y
 \le C\widetilde w(0).
\]
Using concavity again, we have $\widetilde w(y/2)\ge 2^{-m}\widetilde w(0)$
for $y\in Q$. Since $Q\subset\partial v(S)$, by \eqref{rescaled}
and \eqref{polar},
\[
 C\Lambda|S|\ge\int_{Q/2}\widetilde w(y)\dd y
 \ge c\Lambda |Q|\ge \frac{c'\Lambda}{d_*}.
\]
Since $S\subset B_N$, this contradicts $d_*\to0$ and proves
\eqref{positive-height}.

Choose $T$ satisfying \eqref{ball} and \eqref{positive-height}.
By compactness of the support pairs $(x,\omega)$ with
$\omega\cdot e\ge0$, we have $x\cdot e>2\lambda$ for some $\lambda>0$
and all such pairs. Let $J$ be reflection in $x\cdot e=\lambda$. Then
\begin{equation}\label{start}
 J\big(P_T\cap\{x:x\cdot e<\lambda\}\big)\subset P_T .
\end{equation}
Otherwise, let $y$ be the nearest point of $P_T$ to $Jx$ for
some $x$ in this intersection with $Jx\notin P_T$. The outer
normal $\omega=(Jx-y)/|Jx-y|$ satisfies
$\omega\cdot(Jx-x)\ge |Jx-y|>0$. Hence $\omega\cdot e>0$ and
$y\cdot e<Jx\cdot e\le2\lambda$, a contradiction.

\subsection{Excluding boundary contact by reflection}
\begin{proof}[Proof of Proposition~\ref{projection}]
Suppose $0\in\partial P_1$ and choose $T,e,\lambda,J$ as in
\eqref{start}. For $q>0$ let
\[
 F(q)=\int_{\{x\in P_q:\,x\cdot e<\lambda,\ Jx\notin P_q\}}
         w(x)\dd x .
\]
By \eqref{start}, $F(T)=0$. For all sufficiently small $q>0$,
$P_q\subset\{x\cdot e<\lambda\}$ by Lemma~\ref{density}, so
$F(q)=q$ by \eqref{mass}. It suffices to show that $F$ is
nondecreasing.

For $x\in U$ with $x\cdot e<\lambda$, we have $Jx\in U$ and
$w(Jx)\ge w(x)$ since $Jx-x$ is a positive multiple of $e$.
Such a point contributes to $F(q)$ precisely when
$u(x)\le q<u(Jx)$. Writing $Y=Y(q,\omega)$, let
\begin{align*}
 E_q&=\{\omega:Y\cdot e<\lambda,\ JY\notin P_q\},\\
 G_q&=\{\omega:Y\cdot e>\lambda,\ JY\in\intr P_q\}.
\end{align*}
For $0<a<b$, by \eqref{joint} the weighted volume entering the set
in the definition of $F$ during $(a,b]$ is $\int_a^b\sigma(E_q)\dd q$.
For a point leaving this set let $y=Jx$. Then $a<u(y)\le b$ and
$Jy\in\intr P_{u(y)}$ by \eqref{level}. Since $w(x)\le w(y)$,
the weighted volume lost is at most $\int_a^b\sigma(G_q)\dd q$.
Hence
\begin{equation}\label{reflection-difference}
 F(b)-F(a)\ge\int_a^b\big(\sigma(E_q)-\sigma(G_q)\big)\dd q .
\end{equation}

Let $R$ be reflection in the plane $x\cdot e=0$.
For almost every $\omega\in G_q$, both $Y=Y(q,\omega)$ and
$X=Y(q,R\omega)$ are uniquely defined. Since $JY\in\intr P_q$,
we have $JY\cdot\omega<Y\cdot\omega$ and hence $\omega\cdot e>0$.
Also, $JX$ maximizes the scalar product with $\omega$ on $J(P_q)$,
which contains $Y$ in its interior. Thus
\[
 JX\cdot\omega>Y\cdot\omega=h_{P_q}(\omega)\ge X\cdot\omega .
\]
Hence $JX\notin P_q$ and $X\cdot e<\lambda$, i.e., $R\omega\in E_q$.
Since $R$ preserves spherical measure, $\sigma(G_q)\le\sigma(E_q)$.
By \eqref{reflection-difference}, $F$ is nondecreasing, a contradiction.
This proves \eqref{interior} and hence \eqref{disk}.
\end{proof}

\section{Ancient solutions in a cylinder}\label{cylinders}

Let $\Omega\subset\R^m$ be a bounded convex domain, $m+k=n+1$ and
$1\le k\le n$. Write $(y,z)\in\R^m\times\R^k$. By \eqref{volume},
the radius $R_s$ for which $\Omega\times B^k_{R_s}$ has the same
volume as $\Omega_{-s}$ satisfies
\begin{equation}\label{radius}
 |\Omega|b_k R_s^k=|\Omega_{-s}|=c_{n+1} s .
\end{equation}

\begin{proof}[Proof of existence in Theorem~\ref{classification}\,(ii)]
For $T>0$ consider the solution
\[
 \Omega_{-T}^T=\overline\Omega\times\B^k_{R_T},\qquad
 \Omega_{-s}^T=\mathcal S_{T-s} \Omega_{-T}^T,\quad 0<s\le T .
\]
By \eqref{volume}, $|\Omega_{-s}^T|=c_{n+1} s$ and the extinction time
is zero. By $O(k)$ invariance, each nonempty section at fixed $y$
is a ball centered at $z=0$. Let
\[
 \Pi_s^T=\{y:(y,0)\in\Omega_{-s}^T\},\qquad
 L_s=\max_{\Omega_{-s}^T}|z| .
\]
Since $\Pi_s^T\subset\overline\Omega$, we have $L_s\ge R_s$.
Choose $y_*$ such that $\{y_*\}\times\B^k_{L_s}\subset\Omega_{-s}^T$.
For $0<\delta<1$, by convexity,
\[
 ((1-\delta)\Pi_s^T+\delta y_*)\times\B^k_{\delta L_s}
 \subset\Omega_{-s}^T\subset\Pi_s^T\times\B^k_{L_s} .
\]
Taking $\delta=1/2$, we obtain
\begin{equation}\label{finite-radii}
 c |\Pi_s^T| L_s^k\le c_{n+1} s\le b_k |\Pi_s^T| L_s^k .
\end{equation}

The proof of \eqref{increase} uses only convexity, nesting and
\eqref{flux}, which hold also on the finite time interval.
Apply it at $z_0=0$ with $c=1$, $L=R_s$, the zero map and
$W=\sup_{y\in\Omega}|y|$. Since $L_s\ge R_s$ and $R_s^k$ is
proportional to $s$, for $s\le r\le\min(2s,T)$ we have
\[
 |\Pi_r^T|-|\Pi_s^T|\le C(\delta+s^{-1}\delta^{-k}).
\]
Taking $\delta=\frac14 s^{-1/(k+1)}$ and summing over successive
doublings up to $T$, we obtain, since $\Pi_T^T=\overline\Omega$,
\begin{equation}\label{finite-defect}
 0\le|\Omega|-|\Pi_s^T|\le C s^{-1/(k+1)},\qquad 1\le s\le T .
\end{equation}

By \eqref{finite-radii} and \eqref{finite-defect}, for $T\ge s\ge s_0$
with $s_0$ sufficiently large,
\[
 |\Pi_s^T|\ge|\Omega|/2,\qquad R_s\le L_s\le C s^{1/k} .
\]
For $0<s<s_0$ we have $\Omega_{-s}^T\subset\Omega_{-s_0}^T$.
By Blaschke's selection theorem at integer values of $s$ and the
stability of the flow, a subsequence as $T\to\infty$ converges on
compact time intervals to an $O(k)$-invariant ancient solution with
$|\Omega_{-s}|=c_{n+1} s$.

By \eqref{finite-defect}, the projections $\pi_y\Omega_{-s}$ converge
to $\overline\Omega$ in volume and hence in Hausdorff distance as
$s\to\infty$. Given $K_0\Subset\Omega$, choose $0<\delta<1/2$ with
$2\delta\diam\Omega<\dist(K_0,\partial\Omega)$. A contraction of
$\pi_y\Omega_{-s}$ by the factor $1-\delta$ about any of its points
changes its support function by at most $\delta\diam\Omega$.
Thus $K_0$ lies in the interior of every such contraction for large
$s$. Passing to the limit as $T\to\infty$ in the inclusion for
$((1-\delta)\Pi_s^T+\delta y_*)\times\B^k_{\delta L_s}$, we obtain
\[
 K_0\times\B^k_{\delta R_s/2}\subset\intr\Omega_{-s}
 \quad\text{for all large }s .
\]
Thus $\U=\Omega\times\R^k$.
\end{proof}

We next consider any ancient solution sweeping out
$\Omega\times\R^k$. Let $\pi_z$ be the projection onto $\R^k$.
Since $\R^k$ is the space of translations preserving $\U$, by
\eqref{core} and \eqref{radius} we have, for all large $s$,
\[
 \B^k_{cR_s}\subset\pi_z\Omega_{-s}\subset\B^k_{CR_s}.
\]
The following proposition gives a more precise description of
$\Omega_{-s}$.

\begin{proposition}\label{shape}
Suppose $\U=\Omega\times\R^k$. Then, in Hausdorff distance,
\begin{equation}\label{full-limit}
 \{(y,z/R_s):(y,z)\in \Omega_{-s}\}\longrightarrow
 \overline\Omega\times\B^k_1\qquad\text{as }s\to\infty .
\end{equation}
\end{proposition}

\begin{proof}
After a translation we may assume $x_*=0$. For any sequence
$s_i\to\infty$ let $R_i=R_{s_i}$. By \eqref{nest} and compactness,
passing to a subsequence we have
\[
 \{(y,z/R_i):(y,z)\in \Omega_{-s_i q}\}\longrightarrow F_q,\qquad
 P_q=\pi_z F_q ,
\]
locally uniformly for $q>0$. Then $|F_q|=b_k|\Omega|q$ and
\[
 \B^k_{c q^{1/k}}\subset P_q\subset\B^k_{C q^{1/k}}.
\]
We use the proof of Lemma~\ref{density} with $\ell_i=R_i$ and
$A_i(y,z)=(y,z/R_i)$. Since $y$ stays bounded,
$R_i^{-1}\Omega_{-s_iq}\to\{0\}\times P_q$. Thus for almost every
$\theta=(\theta_y,\theta_z)$,
\[
 \frac{\pi_z X(s_iq,\theta)}{R_i}
 \longrightarrow Y\left(q,\frac{\theta_z}{|\theta_z|}\right),
\]
where $Y(q,\omega)$ is the support point of $P_q$ with normal
$\omega$. Applying \eqref{flux} to $\psi(z/R_i)$ and dividing
by $c_{n+1} s_i$ gives \eqref{weight-difference} in the limit.
By \eqref{weight-agree} the normalized section volume
\[
 w(z)=\frac{|\{y:(y,z)\in F_q\}|}{|F_1|},\qquad z\in\intr P_q,
\]
is independent of $q$. Since $w^{1/m}$ is positive and concave on
$\bigcup_{q>0}\intr P_q=\R^k$, it is constant.

Each $(y,0)$ with $y\in\Omega$ eventually belongs to $\Omega_{-s_iq}$.
Hence $w=w(0)=|\Omega|/|F_1|=1/b_k$. Every section over $\intr P_q$
has full volume in $\overline\Omega$ and so equals $\overline\Omega$.
By closure $F_q=\overline\Omega\times P_q$. Thus \eqref{weighted}
gives \eqref{flux} for $P_q$ with constant $b_k$. If $k\ge2$,
$kb_k=c_k$, so $P_{ks}$ is a viscosity solution in reverse time by
Lemma~\ref{contract}. Its eccentricity is bounded and
Proposition~\ref{round} in dimension $k$ gives $P_q=\B^k_{q^{1/k}}$.
For $k=1$, testing \eqref{weighted} on the two half-lines gives
$P_q=[-q,q]$ since $P_q\to\{0\}$ as $q\downarrow0$. This proves
\eqref{full-limit}.
\end{proof}

For fixed $0<\eta<1$, by \eqref{full-limit} we have
\[
 K_0\times\B^k_{(1-\eta)R_s}\subset\Omega_{-s}
\]
for each $K_0\Subset\Omega$ and all sufficiently large $s$. For
$k\ge2$ the inclusion holds also when $K_0$ is a closed ball in
$\overline\Omega$ tangent to $\partial\Omega$. In particular,
$M_{-s}$ contains flat disks of dimension $k$.

Hamilton \cite{Flat} observed that a flat side may persist for
positive time. See also Chopp, Evans and Ishii \cite{CEI} on
waiting times, and Andrews \cite[Theorem 23]{And} on cylindrical
pieces of the initial hypersurface. For parabolic Monge--Amp\`ere
equations, Daskalopoulos and Savin \cite{DS} showed that if a
contact set with a supporting plane contains a line segment and
has an extreme point in the interior of the domain, then the
initial graph coincides with the plane on the whole contact set.
They also proved
$C^{1,\alpha}$ estimates at points where the solution separates
from its initial data. The regularity of the moving
interface was studied by Daskalopoulos and Hamilton \cite{DH},
Daskalopoulos and Lee \cite{DL}, and, in higher dimensions, by
Huang, Wang and Zhou \cite{HWZ1,HWZ2}. For short time existence
up to the free boundary, see also Chau and Weinkove \cite{CW}.
In $\R^3$, Choi, Daskalopoulos and Lee \cite{CDL} showed that a
translator has flat sides if the boundary of its base contains a
line segment.

For uniqueness we also need to estimate the measure of the set
where the section fails to contain $\B^k_{(1-\eta)R_s}$. This
estimate holds even for $k=1$.

\begin{proposition}\label{faces}
Suppose $\U=\Omega\times\R^k$. For $0<\eta<1$ let
\[
 A_s(\eta)=\{y\in\overline\Omega:
 \{y\}\times\B^k_{(1-\eta)R_s}\subset\Omega_{-s}\}.
\]
If $k\ge2$, then for each $y_0\in\Omega$ and
$a=\dist(y_0,\partial\Omega)$ we have $\B_a(y_0)\subset A_s(\eta)$
for all sufficiently large $s$. In particular, at each
$y\in\partial B_a(y_0)\cap\partial\Omega$,
\[
 \{y\}\times\B^k_{(1-\eta)R_s}\subset M_{-s}.
\]
For every $k\ge1$, with $\lambda=1/(2m)$ and $s$ sufficiently large,
\begin{equation}\label{area-error}
 |\Omega\setminus A_s(\eta)|\le C_\eta s^{-1-k\lambda}.
\end{equation}
\end{proposition}

\begin{proof}
Let $k\ge2$, $a=\dist(y_0,\partial\Omega)$, $\tau=1/4$ and
$\delta=\eta/4$. By \eqref{full-limit}, for all sufficiently large $S$,
\[
 \B_{\tau a}(y_0)\times\B^k_{(1-\eta+2\delta)R_s}
 \subset\intr\Omega_{-s}\qquad(s\ge S).
\]
Fix $|z_0|\le(1-\eta)R_S$ and $3/4<\gamma<1$.
For $s\ge S$ set
\[
 \rho=\frac{|\zeta|}{\delta R_s},\qquad
 r(\zeta,s)=a\big(\gamma-(\gamma-\tau)\rho^4\big).
\]
Consider the bodies
\[
 F_s=\{(y,z_0+\zeta):\rho\le1,\ |y-y_0|\le r(\zeta,s)\}.
\]
On $\rho=1$, we have $r=\tau a$ and
$|z_0+\zeta|\le(1-\eta+\delta)R_s$. Hence this part of $F_s$ lies in
$\intr\Omega_{-s}$. Since $\B_{\gamma a}(y_0)\Subset\Omega$
and $|z_0|/R_T\to0$, we have $F_T\subset\intr\Omega_{-T}$ for large
$T$ by \eqref{full-limit}.

On $|y-y_0|=r$ and $\rho<1$, put $v=(1+|D_\zeta r|^2)^{1/2}$.
The $m-1$ spherical curvatures are $1/(rv)$ and the product of
the other curvatures is $\det(-D_\zeta^2r)/v^{k+2}$. Thus the
Gauss curvature and the inward speed in forward time are
\[
 K_F=\frac{\det(-D_\zeta^2r)}{r^{m-1}v^{n+2}},
 \qquad V=\frac{r_s}{v}.
\]
Since $r\ge\tau a$, $r_s=4a(\gamma-\tau)\rho^4/(ks)$ and
$|D_\zeta^2 r|\le Ca\rho^2/(\delta R_s)^2$, for $0<\rho<1$ we get
\[
 \frac{K_F}{V}\le
 C_\tau\frac{a^{k-m}}{s\delta^{2k}}\rho^{2k-4}<1 .
\]
Here we used $R_s^k=c_{n+1} s/(b_k|\Omega|)$ and $2k-4\ge0$, taking
$S$ sufficiently large independently of $\gamma$ and $z_0$.

Approximate the solution on $[S,T]$ by smooth strictly convex flows
as in Lemma~\ref{weak}. By compactness the inclusions at $T$ and on
$\rho=1$ remain strict. Suppose there is a first contact at $s$ as
$s$ decreases from $T$. At the contact point $0<K\le K_F$, so
$\rho>0$. Fix the common outer normal $\nu$. Let $h(q)$ be the support
function of the approximating body in this direction and $x(q)$ the
point on the barrier with $\zeta$ and the direction of $y-y_0$ fixed.
Since $h(q)\ge x(q)\cdot\nu$ for $q\ge s$ near $s$, with equality at
$s$, we have
\[
 0\le\left.\frac{d}{dq}\big(h(q)-x(q)\cdot\nu\big)\right|_{q=s}
 =K-V\le K_F-V<0 .
\]
This is a contradiction. Passing to the limit, we obtain
$F_S\subset\Omega_{-S}$. Taking $\zeta=0$ and letting $\gamma\uparrow1$,
we obtain $\B_a(y_0)\subset A_S(\eta)$. Points of $\Omega_{-S}$
over $\partial\Omega$ lie on $M_{-S}$.

We now prove \eqref{area-error} for $k\ge1$. Write
$S_s(z)=\{y:(y,z)\in\Omega_{-s}\}$ and fix $|z|\le(1-\eta)R_s$.
By \eqref{full-limit}, $B_{\eta R_q/2}(z)\subset\pi_z\Omega_{-q}$
for all $q\ge s$ if $s$ is large. Applying \eqref{increase} at
this same $z$ on $[q,2q]$ with $L=R_q$, $c=\eta/2$ and
$\delta=(\eta/8)q^{-1/(k+1)}$, as in \eqref{finite-defect}, gives
\[
 |S_{2q}(z)|-|S_q(z)|\le C_\eta q^{-1/(k+1)}.
\]
Since $\U=\Omega\times\R^k$, summation over $q=2^js$ gives
$|\Omega\setminus S_s(z)|\le C_\eta s^{-1/(k+1)}$ uniformly in $z$.

Translate so that $B_b\subset\Omega\subset B_D$. For a closed convex
set $E\subset\overline\Omega$, a deficit $h$ in its support function
in any unit direction gives $|\Omega\setminus E|\ge ch^m$. Indeed,
the cap of height $h$ contains a copy of $B_b$ contracted by $h/(2D)$
about a support point of $\overline\Omega$. Thus
$h_{S_s(z)}\ge h_{\overline\Omega}-C_\eta s^{-1/(m(k+1))}$ on the unit
sphere. Since $h_{\overline\Omega}\ge b$, intersecting over $z$ gives
\begin{equation}\label{inner-base}
 (1-C_\eta s^{-\beta})\overline\Omega\subset A_s(\eta),
 \qquad \beta=\frac1{m(k+1)} .
\end{equation}

Suppose \eqref{inner-base} holds for every $\eta$ with some $\beta>0$.
At a support point $(y,z)$ of $\Omega_{-q}$ with $q\ge s$ and
$|z|\le(1-3\eta/4)R_s$, comparison with the product given by
\eqref{inner-base} at $q$ with $\eta/2$ gives
\[
 (\eta/4)R_q|\theta_z|\le C_\eta q^{-\beta}
 h_{\overline\Omega}(\theta_y)\le C'_\eta q^{-\beta}.
\]
These normals have spherical measure at most $C_\eta q^{-1-k\beta}$.
Integrating \eqref{flux} from $s$ to infinity, we obtain
\[
 |(\Omega\times\B^k_{(1-3\eta/4)R_s})\setminus\Omega_{-s}|
 \le C_\eta\int_s^\infty q^{-1-k\beta}\dd q\le C'_\eta s^{-k\beta}.
\]
For $y\in\Omega\setminus A_s(\eta)$ choose a point of
$\B^k_{(1-\eta)R_s}$ outside the section at $y$. At least half
the ball of radius $\eta R_s/4$ about this point lies outside
the section, by separation. Integrating in $y$ and dividing by $c_\eta R_s^k$, we get
\[
 |\Omega\setminus A_s(\eta)|\le C_\eta s^{-1-k\beta}.
\]
The cap estimate applied to $A_s(\eta)$ now gives \eqref{inner-base}
with exponent $(1+k\beta)/m>1/(2m)$. Repeating the last argument
with $\beta=1/(2m)$ proves \eqref{area-error}.
\end{proof}

\begin{proposition}\label{smooth}
Every smooth compact convex ancient solution of \eqref{flow} has
positive principal curvatures. It either consists of shrinking
spheres or sweeps out, up to rotation, a cylinder $\Omega\times\R$
with bounded convex domain $\Omega\subset\R^n$.
\end{proposition}

\begin{proof}
A smooth convex solution agrees with the viscosity solution by
comparison with smooth strictly convex test flows. Let
$0\le\kappa_1\le\cdots\le\kappa_n$ be the principal curvatures.
We show that $\mu=\kappa_1+\kappa_2>0$ everywhere.

Use a normal parametrization and fix a material point on a compact
time interval before extinction. Denote the metric and the second
fundamental form by $g$ and $h$, respectively. At each time choose
an orthonormal frame diagonalizing $h$ at this point. We claim that
\begin{equation}\label{rank}
 |K|+|\nabla^2 K|\le C\mu .
\end{equation}
All constants here may depend on the smooth flow on this interval.
For any unit tangent vector $v$, parallel translate $v$ along
unit speed geodesics. The resulting function $h(v,v)$ is
nonnegative with bounded second derivative. By Taylor's formula,
$|(\nabla h)(v,v)|\le C\sqrt{h(v,v)}$. Applying this to $e_i$
and $(e_1\pm e_2)/\sqrt2$ gives
\[
 |\nabla h_{ij}|\le C\sqrt\mu,\qquad 1\le i,j\le2 .
\]
Differentiating $K=\det(g^{-1}h)$ twice and using $\nabla g=0$, we
see that each term contains $\kappa_1$ or $\kappa_2$, except possibly
for terms with two first derivatives of $h$. If both factors are
missing, the differentiated entries belong to the first $2\times2$
block. Their product is bounded by $C\mu$ by the preceding inequality.
This proves \eqref{rank}.

The evolution equations
\[
 \partial_t g_{ij}=-2K h_{ij},\qquad
 \partial_t h_{ij}=\nabla_i\nabla_j K-K h_i^{\,l}h_{lj}
\]
give $|\partial_t h|\le C\mu$.
Suppose $\mu=0$ at time $t_0$. Choose two independent null vectors
$v_1,v_2$ of $h$ at this point and keep them fixed in the parameter
domain. Then
\[
 0\le\mu\le C f,\qquad f=h(v_1,v_1)+h(v_2,v_2),\qquad
 f'\le C\mu\le C'f ,
\]
where we used the minimum of the trace of $h$ on two-planes and
the uniform equivalence of the metrics. Since $f(t_0)=0$, we have
$f=0$ on the rest of the interval. As the interval is arbitrary,
$K=0$ at this material point until extinction. The point
therefore remains fixed and must coincide with $x_*$. This contradicts
$x_*\in\intr\Omega_{t_0}$ by Proposition~\ref{round}.

By compactness $\kappa_1+\kappa_2$ has a positive lower bound on
each time slice. By the second part of Andrews' Theorem~23 in
\cite{And}, with $k=1$ and $\alpha=1$ in his notation, all later
slices are strictly convex. Since the initial slice is arbitrary,
the solution is strictly convex for all $t<0$. In case~(ii) of
Theorem~\ref{classification}, Proposition~\ref{faces} then rules
out $k\ge2$.
\end{proof}

\section{Uniqueness}\label{unique}

Let two ancient solutions sweep out $\Omega\times\R^k$ and become
extinct at time zero. Both bodies have volume $c_{n+1} s$ at time $-s$.
By \eqref{comparison}, it suffices to prove that after a fixed
translation along $\R^k$,
\begin{equation}\label{difference}
 |\Omega_{-s}^1\setminus \Omega_{-s}^2|\to0\qquad\text{as }s\to\infty .
\end{equation}

\subsection{One unbounded direction}
Let $k=1$. Write $(x,z)\in\R^n\times\R$ and let $\Pi_s$ be the projection
of $\intr \Omega_{-s}$ onto the $x$-plane. For $x\in\Pi_s$, define
$f^\pm(x,s)$ by
\[
 (x,z)\in\intr \Omega_{-s}\quad\Longleftrightarrow\quad
 -f^-(x,s)<z<f^+(x,s).
\]
Then $\Pi_s$ increases to $\Omega$. By \eqref{concavity}, both
$f^+$ and $f^-$ are concave in $(x,s)$ on their common domain.
Put $\lambda=c_{n+1}/(2|\Omega|)$, so $R_s=\lambda s$. In integrals
over $\Omega$ and in $L^1(\Omega)$ we extend both heights by zero.

\begin{proposition}\label{ends}
There is a convex function $v_\Omega\in L^1(\Omega)$ with
$\int_\Omega v_\Omega\dd x=0$, depending only on $\Omega$.
For every solution sweeping out $\Omega\times\R$ there is a
constant $a\in\R$ such that
\begin{equation}\label{ends-limit}
 f^\pm(\cdot,s)-\lambda s\longrightarrow -v_\Omega\pm a
 \quad\text{in }L^1(\Omega)\quad\text{as }s\to\infty .
\end{equation}
\end{proposition}

\begin{proof}
Write $f$ for either height. By Proposition~\ref{shape},
\begin{equation}\label{speeds-limit}
 \frac{f(x,s)}s\to\lambda\quad\text{locally uniformly in }\Omega .
\end{equation}
Indeed, for any $K_0\Subset\Omega$ and $0<\eta<1$,
$K_0\times[-(1-\eta)\lambda s,(1-\eta)\lambda s]\subset\Omega_{-s}$
for large $s$, while $|z|\le(1+\eta)\lambda s$ on $\Omega_{-s}$.
By concavity of $f$ in $s$ and \eqref{speeds-limit},
\begin{equation}\label{excess}
 f(x,q)-f(x,s)\ge\lambda(q-s),\qquad q>s,\quad x\in\Pi_s .
\end{equation}

We first show that for every $s>0$ and every bounded nonnegative
Borel function $\varphi$ on $\R^n$,
\begin{equation}\label{transport}
 \lambda\int_{\Pi_s}\varphi(-Df(x,s))\dd x
 \le\int_{\R^n}\frac{\varphi(\xi)}{(1+|\xi|^2)^{(n+1)/2}}\dd\xi .
\end{equation}

Consider the upper graph. By concavity and \eqref{excess}, the map
$(x,s)\mapsto(x,f^+(x,s))$ is locally Lipschitz and one-to-one.
The point $(x,f^+(x,s))$ first enters the body at $s$, since for
$q<s$ close to $s$ we have $x\in\Pi_q$ and $f^+(x,q)<f^+(x,s)$.
The Jacobian and the outer unit normal satisfy, almost everywhere,
\[
 f_s^+\ge\lambda,\qquad
 \theta=\frac{(-Df^+,1)}{\sqrt{1+|Df^+|^2}} .
\]
Applying the area formula on compact subsets of
$\{(x,s):a<s<b,\ x\in\Pi_s\}$ and exhausting this set, we obtain by
\eqref{entry}, with $\xi=\theta'/\theta_{n+1}$ on the upper hemisphere,
\begin{align*}
 \lambda\int_a^b\int_{\Pi_s}\varphi(-Df^+)\dd x\dd s
 &\le\int_a^b\int_{\Pi_s}\varphi(-Df^+)f_s^+\dd x\dd s\\
 &\le (b-a)\int_{\R^n}\frac{\varphi(\xi)}{(1+|\xi|^2)^{(n+1)/2}}\dd\xi .
\end{align*}
For the lower graph use $\xi=\theta'/|\theta_{n+1}|$. For bounded
continuous $\varphi$ the integral on the left of \eqref{transport}
is continuous in $s$. Indeed, as $s_j\to s$, the closed projections
converge in Hausdorff distance and $f(\cdot,s_j)\to f(\cdot,s)$
locally uniformly in $\Pi_s$. By concavity the gradients converge
almost everywhere. Letting $a,b\to s$, we obtain \eqref{transport}
for every $s$, and then for bounded nonnegative Borel $\varphi$
by comparison of the two measures.

Fix $x_0\in\Omega$. We claim that for $1<p<n/(n-1)$,
\begin{equation}\label{lp}
 \int_{\Pi_s}|f(x,s)-f(x_0,s)|^p\dd x\le C
\end{equation}
for all sufficiently large $s$, where $C$ is independent of $s$.
By \eqref{transport}, for $a>0$,
\begin{equation}\label{tail}
 \lambda|\{x\in\Pi_s:|Df(x,s)|>a\}|
 \le\int_{|\xi|>a}\frac{\dd\xi}{(1+|\xi|^2)^{(n+1)/2}}
 \le \frac C a .
\end{equation}
It follows that at every point of differentiability,
\begin{equation}\label{local-grad}
 |Df(x,s)|\le Ch^{-n}\quad\text{if }B_h(x)\subset\Pi_s .
\end{equation}
Indeed, suppose $Df(x,s)\ne0$. For almost every $y\in B_h(x)$
in the cone $(x-y)\cdot Df(x,s)\ge |x-y||Df(x,s)|/2$, by concavity,
\[
 (x-y)\cdot Df(y,s)\ge(x-y)\cdot Df(x,s)\ge\tfrac12|x-y||Df(x,s)|.
\]
Thus $|Df(y,s)|\ge|Df(x,s)|/2$ on a set of measure at least $ch^n$.
Taking $a=|Df(x,s)|/4$ in \eqref{tail}, we obtain \eqref{local-grad}.

Take $x_0=0$ and write $v(x)=f(0,s)-f(x,s)$. For large $s$,
$B_r\subset\Pi_s\subset B_R$ with fixed $r,R>0$. Since
$B_{(1-t)r}(tx)\subset\Pi_s$, integration of \eqref{local-grad}
along rays gives $|v(tx)|\le C(1-t)^{1-n}$ for $0<t<1$, first
for almost every $x$ and then by continuity. A supporting plane
at zero gives $v\ge-C$ by the same interior bound.
For $a$ large choose $1-t=(2C/a)^{1/(n-1)}$. Where $v(x)>a$,
convexity gives, almost everywhere,
\[
 R|Dv(x)|\ge x\cdot Dv(x)\ge\frac{v(x)-v(tx)}{1-t}
 \ge ca^{n/(n-1)} .
\]
Thus $|\{|v|>a\}|\le Ca^{-n/(n-1)}$ by \eqref{tail}.
Integrating against $pa^{p-1}\dd a$ proves \eqref{lp}.

For $s$ sufficiently large let
\[
 v^\pm(x,s)=f^\pm(x_0,s)-f^\pm(x,s),\qquad x\in\Pi_s .
\]
By \eqref{local-grad} and $v^\pm(x_0,s)=0$, any sequence $s_j\to\infty$
has a subsequence along which $v^\pm(\cdot,s_j)$ converge locally
uniformly in $\Omega$. Let $v$ be a limit for either sign. By
convexity the gradients converge almost everywhere.
The difference of the measures in \eqref{transport} is nonnegative
and has mass $\lambda(|\Omega|-|\Pi_s|)\to0$. Thus for bounded
continuous $\varphi$,
\begin{equation}\label{profile}
 \lambda\int_\Omega\varphi(Dv)\dd x
 =\int_{\R^n}\frac{\varphi(\xi)}{(1+|\xi|^2)^{(n+1)/2}}\dd\xi .
\end{equation}
This is the transport equation for the translator of Urbas
\cite{U1,U2}. Extend $v$ by $+\infty$ outside $\Omega$ and divide
both measures by their common mass. Since the source measure is
absolutely continuous, $Dv$ is uniquely determined almost everywhere
by McCann's theorem \cite[Main Theorem]{Mc} (see also Brenier
\cite{Bre}). As $v(x_0)=0$, the limit is the same for both signs
and all solutions. Thus $v^\pm(\cdot,s)\to v$ locally uniformly in
$\Omega$. Extending $v^\pm$ by zero outside $\Pi_s$, we also have
\begin{equation}\label{lone}
 \lim_{s\to\infty}\int_\Omega|v^\pm(x,s)-v(x)|\dd x=0.
\end{equation}
Indeed, by \eqref{lp} and H\"older's inequality,
$\int_E|v^\pm|\dd x\le C|E|^{1-1/p}$ for any measurable
$E\subset\Omega$. The same bound holds for $v$ by Fatou's lemma.

It remains to find the limits of
\[
 b^\pm(s)=f^\pm(x_0,s)-\lambda s .
\]
By \eqref{excess}, both functions are nondecreasing for large $s$.
Since $c_{n+1}=2\lambda|\Omega|$, by \eqref{volume},
\begin{align*}
 2\lambda|\Omega|s
 &=\int_{\Pi_s}(f^++f^-)\dd x\\
 &=|\Pi_s|(2\lambda s+b^++b^-)-\int_{\Pi_s}(v^++v^-)\dd x .
\end{align*}

Since $A_s(1/2)\subset\overline{\Pi_s}$, Proposition~\ref{faces}
with $k=1$ gives
\begin{equation}\label{loss}
 s|\Omega\setminus\Pi_s|\le Cs^{-1/(2n)}\longrightarrow0 .
\end{equation}

By the volume identity above, \eqref{lone} and \eqref{loss},
\[
 \lim_{s\to\infty}\big(b^+(s)+b^-(s)\big)
 =\frac2{|\Omega|}\int_\Omega v(x)\dd x .
\]
By monotonicity both limits exist and are finite. Thus
$b^\pm(s)\to\bar v\pm a$ for some $a\in\R$, where
$\bar v=|\Omega|^{-1}\int_\Omega v\dd x$. Let $v_\Omega=v-\bar v$,
which is independent of $x_0$ since changing $x_0$ adds a constant
to $v$. On $\Pi_s$ we have $f^\pm-\lambda s=b^\pm-v^\pm$, while
\[
 \int_{\Omega\setminus\Pi_s}|f^\pm-\lambda s|\dd x
 =\lambda s|\Omega\setminus\Pi_s|\to0.
\]
Now \eqref{ends-limit} follows from \eqref{lone}.
\end{proof}

\begin{proof}[Proof of uniqueness in Theorem~\ref{classification}\,(ii) for $k=1$]
Translation by $be_{n+1}$ changes the two heights on $\Pi_s$ to
$f^++b$ and $f^--b$.
Since $\Pi_s\uparrow\Omega$, the constant $a$ in \eqref{ends-limit}
changes to $a+b$. We may therefore assume that both solutions have
the same $a$. Comparing the vertical intervals, we obtain
\[
 |\Omega_{-s}^1\setminus\Omega_{-s}^2|
 \le\int_\Omega\big(|f_1^+-f_2^+|
             +|f_1^--f_2^-|\big)\dd x .
\]
The inequality holds also when one interval is empty, by the zero
extension. By \eqref{ends-limit} the right hand side tends to zero.
\end{proof}

\subsection{Several unbounded directions}
For $k\ge2$ put $m=n+1-k$. Let $M_t^1$ be any solution in the cylinder
and $M_t^2$ the $O(k)$-invariant solution constructed in
Section~\ref{cylinders}. Suppose they are not translates. As a
translation matching two slices at the same time must also match
the extinction points, there exists $s_0>0$ such that the bodies
at time $-s_0$ are not translates. Large translates are disjoint.
Hence by compactness and \eqref{comparison},
\begin{equation}\label{separation}
 \inf_{a\in\R^k}|\Omega_{-s}^1\mathbin{\triangle}
 (\Omega_{-s}^2+(0,a))|\ge b_0>0,\qquad s\ge s_0 .
\end{equation}

By \eqref{full-limit} the radii of the sections of the two bodies
differ by $o(R_s)$ on compact subsets of $\Omega$. To use
\eqref{separation} we need to compare them on a larger set.

Fix a large dyadic $T$ and let $R=R_s$. For
$1<p<\min\{2,1+k/(2m)\}$, by Proposition~\ref{faces} there is a
convex domain $K=K_T\subset\Omega$ such that
\begin{equation}\label{small-base}
 |\Omega\setminus K|=o(T^{-p})
\end{equation}
and for both bodies, uniformly for $T/2\le s\le4T$,
\begin{equation}\label{sandwich}
 \overline K\times\B^k_{(1-o(1))R}
 \subset \Omega_{-s}^i\subset\overline\Omega\times\B^k_{(1+o(1))R}.
\end{equation}
Indeed, for fixed $\eta>0$ take a mesh of $[T/2,4T]$ with
successive radii in ratio at most $1+\eta$ and $O_\eta(1)$ points.
Intersect the sets $A_s(\eta)$ for both solutions at the mesh
points and take the interior. By \eqref{area-error} and nesting,
\[
 |\Omega\setminus K|\le C_\eta T^{-1-k/(2m)},\qquad
 \overline K\times\B^k_{(1-\eta)R/(1+\eta)}\subset\Omega_{-s}^i .
\]
Let $\eta\downarrow0$ sufficiently slowly and use \eqref{full-limit}
for the outer inclusion. By convexity $K$ contains a fixed ball
for large $T$.

For $s\in[T,2T]$ and $|a|\le R/4$, put
\[
 Q=K\times S^{k-1},\qquad q=(y,\omega),\qquad
 \dd q=\dd y\dd A(\omega),
\]
where $\dd A$ is spherical area. For $q\in Q$ let
\[
 r_1=\max\{r:(y,a+r\omega)\in\Omega_{-s}^1\},\quad
 r_2=\max\{r:(y,r\omega)\in\Omega_{-s}^2\} .
\]
By symmetry $r_2$ is independent of $\omega$. At fixed $a$ let
\[
 g_i=r_i^{k-1}\partial_s r_i,\qquad g_*=R^{k-1}R'=\frac{R^k}{ks} .
\]
For $|a|=o(R)$, uniformly wherever the derivatives exist,
\begin{equation}\label{bounded-speed}
 r_i=(1+o(1))R,\qquad g_i=(1+o(1))g_*
\end{equation}
as $T\to\infty$. The first assertion follows from \eqref{sandwich}.
By \eqref{concavity}, $r_i$ is concave in $s$. Hence for $0<\delta<1/2$,
\[
 \frac{r_i((1+\delta)s)-r_i(s)}{\delta s}\le\partial_s r_i
 \le\frac{r_i(s)-r_i((1-\delta)s)}{\delta s} .
\]
Dividing by $R/s$ and letting $T\to\infty$ and then $\delta\downarrow0$,
we obtain $s\partial_s r_i/R\to1/k$. For fixed $\delta$ the same
inequalities imply local Lipschitz continuity in $s$, uniformly
for $|a|\le R/4$.

To estimate $r_1-r_2$ we use a function $\Phi$ which is quadratic
to leading order at zero and grows like $|t|^p$ at infinity. For
$L\ge1$ let
\[
 \psi(t)=t(1+t^2/L^2)^{(p-2)/2},\qquad
 \Phi(t)=\int_0^t\psi(u)\dd u .
\]
By direct computation, for $t>0$,
\begin{equation}\label{psi}
 p-1\le\frac{t\psi'(t)}{\psi(t)}\le1,\quad
 p\Phi(t)\le t\psi(t)\le2\Phi(t),\quad 0<\psi'(t)\le1 .
\end{equation}
Moreover, $|\psi(t)|^2\le 2\Phi(t)$ and $\Phi(t)\ge c_p|t|^p$ for
$|t|\ge1$, uniformly in $L$. For fixed $L$ we also have
$\Phi(t)\le C_L|t|^p$ and $|\psi(t)|\le C_L|t|^{p-1}$.

For $N>0$ let $f=(r_1-r_2)/N$, $\epsilon=N/R$ and
\begin{align}
 J(s,a,N)&=\frac1{R^{k-1}N}\int_Q\int_{r_2}^{r_1}
  \psi\left(\frac{r-r_2}{N}\right)r^{k-1}\dd r\dd q\label{modular}\\
 &=\int_Q\int_0^f \psi(u)(r_2/R+\epsilon u)^{k-1}\dd u\dd q .\label{scalar}
\end{align}
By \eqref{sandwich} and \eqref{scalar}, $J$ is comparable to
$\int_Q\Phi(f)\dd q$.
Since the volume of either body over $\Omega\setminus K$ is
$O(T|\Omega\setminus K|)=o(1)$, by \eqref{separation},
\begin{equation}\label{nonzero}
 \frac{b_0}2\le\frac1k\int_Q|r_1^k-r_2^k|\dd q
 \le C R^{k-1}N\int_Q |f|\dd q .
\end{equation}
Thus $J$ decreases strictly from infinity to zero with $N$.
Define $N(s,a)$ and $N_T(s)$ by
\[
 J(s,a,N(s,a))=1,\qquad N_T(s)=\min_{|a|\le R/4}N(s,a) .
\]
Continuity follows by dominated convergence and strict monotonicity.

At any minimizing center, uniformly in $L\ge1$,
\begin{equation}\label{scale}
 c R^{1-k}\le N=N_T(s)=o(R),\quad |a|=o(R),\qquad
 \int_Q\Phi(f)\dd q=1+o(1).
\end{equation}
Indeed, since $J=1$, we have $\int_Q|f|^p\dd q\le C$. The lower
bound for $N$ follows from \eqref{nonzero}. Taking $a=0$ and using
$\Phi(t)\le t^2/2$, we obtain
\[
 N_T(s)\le N(s,0)\le C\|r_1-r_2\|_\infty=o(R).
\]
If $|a|\ge cR$ along a subsequence, then by \eqref{sandwich},
$|r_1-r_2|\ge c'R$ for $\omega\cdot a\ge |a|/2$ and all $y\in K$.
This contradicts $\int_Q|r_1-r_2|\dd q=N_T\int_Q|f|\dd q=o(R)$.
The last assertion follows from \eqref{scalar}.

At a minimizing center we also have
\begin{equation}\label{center}
 \int_Q f\dd q=o(1),\qquad \int_Q\omega\psi(f)\dd q=o(1).
\end{equation}
Since the bodies have equal volume, by \eqref{small-base},
\[
 \left|\int_Q(r_1^k-r_2^k)\dd q\right|\le CT|\Omega\setminus K|=o(1).
\]
The first assertion follows from
$r_1^k-r_2^k=(1+o(1))kR^{k-1}Nf$, $R^{k-1}N\ge c$ and
$\int_Q|f|\dd q\le C$.

For the second assertion fix $N=N_T(s)$. Since $J$ is decreasing
in $N$, $J(s,\cdot,N)$ attains its minimum at $a$. Let $\nu$ be
an outer unit normal to the section at $a+r_1\omega$. By
\eqref{sandwich} and \eqref{scale},
\[
 (1-o(1))R\le r_1\nu\cdot\omega\le r_1=(1+o(1))R .
\]
For $b$ small, by the supporting plane inequality,
\[
 (r_1(a+b)-r_1(a))\nu\cdot\omega\le-\nu\cdot b .
\]
Interchanging the centers, we see that $r_1$ is uniformly Lipschitz
in $a$. Where the normal is unique, the two inequalities determine
the derivative. Thus for almost every $\omega$,
\[
 D_a r_1=-\frac{\nu}{\nu\cdot\omega}
 =-\omega+\frac{\nabla_\omega r_1}{r_1}=-\omega+o(1),
\]
where we used the normal to the radial graph. Differentiating
\eqref{modular} with respect to $a$, we obtain
\[
 0=ND_a J=\int_Q\psi(f)(r_1/R)^{k-1}D_a r_1\dd q .
\]
Since $\int_Q|\psi(f)|\dd q\le C$, we obtain \eqref{center}.

In view of \eqref{scale}, it suffices to prove that for some fixed
$L\ge1$ and $c>1$,
\begin{equation}\label{faster}
 \frac{N_{2T}(2T)}{R_{2T}}\ge c\,\frac{N_T(T)}{R_T}
\end{equation}
for all sufficiently large dyadic $T$.

To estimate $\int_Q\psi(f)(g_1-g_2)\dd q$ in the time derivative
of \eqref{modular}, we compare support points with the same normal.
Write
\[
 \theta=\frac{(\xi,\eta)}{\sqrt{1+|\xi|^2}},\qquad
 \dd\mu(\xi)=\frac{\dd \xi}{(1+|\xi|^2)^{(n+1)/2}},\qquad
 \dd\pi=\dd\mu(\xi)\dd A(\eta) ,
\]
where $\xi\in\R^m$, $\eta\in S^{k-1}$ and $\dd\pi$ is spherical
area on $S^n$. In coordinates centered at $a$ for the first
body and at zero for the second, put
\[
 H_i(\xi,\eta)=\max_{(y,\omega)\in\overline Q}
 \{\xi\cdot y+r_i(y,\omega)\,\omega\cdot\eta\} .
\]
Let $X_i=(y_i,\omega_i)$ be the maximizers. They are unique almost
everywhere, and $\omega_2=\eta$ by symmetry.

For almost every $s\in[T,2T]$ and all $|a|\le R/4$ we have
\begin{equation}\label{push}
 \int\varphi(X_i)\dd\pi=\int_Q\varphi(q)g_i(q)\dd q+\int\varphi\dd\nu_i
\end{equation}
for bounded Borel $\varphi$ on $\overline Q$, where $\nu_i\ge0$ and
\begin{equation}\label{lost-flux}
 e(s)=\nu_1(\overline Q)+\nu_2(\overline Q),\qquad
 \int_T^{2T}e(s)\dd s=o(T^{1-p}) .
\end{equation}

Let $Z_i$ be the support point of the full body $\Omega_{-s}^i$
and $E_i$ the set of normals for which it lies over $K$.
By \eqref{flux}, for almost every $s$,
\[
 \frac{d}{ds}\int_{\Omega_{-s}^i}\mathbf1_K(y)h(y,z)\dd y\dd z
 =\int_{E_i} h(Z_i)\dd\pi
\]
simultaneously for all continuous $h$ on a fixed ball containing
the bodies. Indeed, first take a countable dense family including
$1$. The difference quotients are bounded by $c_{n+1}\|h\|_\infty$
by nesting and \eqref{volume}.

Fix such an $s$ and any admissible center. For $h=1$ the integral
on the left equals $\int_Q r_i^k\dd q/k$, independently of the
center. By concavity in time and the secant bounds above,
\[
 0=\int_Q r_i^{k-1}(\partial_s^-r_i-\partial_s^+r_i)\dd q .
\]
The integrand is nonnegative, so $\partial_s r_i$ exists almost
everywhere in $Q$ for each center at this same $s$. Integrating
along rays and differentiating at fixed center $a_i$ ($a_1=a$,
$a_2=0$), we obtain
\[
 \int_{E_i}h(Z_i)\dd\pi
 =\int_Q h(y,a_i+r_i\omega)g_i\dd q .
\]
By equality of measures we may take $h(y,z)=
\varphi(y,(z-a_i)/|z-a_i|)$, defined arbitrarily at $z=a_i$.
On $E_i$ the support point is unchanged upon restriction to
$\overline K$. This proves \eqref{push} with $\nu_i$ the image
under $X_i$ of $\dd\pi$ on the complement of $E_i$. Its mass
integrated in time is the volume gained outside $K$, at most
$CT|\Omega\setminus K|=o(T^{1-p})$ by \eqref{small-base}.
By symmetry $g_2$ and membership in $E_2$ are independent of the angle.

At a minimizing center set
\[
 l=(H_1-H_2)/N,\qquad f_i=f(X_i),\qquad
 I=\int_Q f\psi(f)\dd q .
\]
Evaluating $H_1$ at $X_2$ and $H_2$ at $(y_1,\eta)$, we obtain
\begin{equation}\label{ordering}
 f_2\le l\le f_1,\qquad
 f_1-l\ge \frac{r_1(X_1)}{N}(1-\omega_1\cdot\eta).
\end{equation}
In particular $\psi(f_1)\ge\psi(f_2)$. For \eqref{faster} we need
the following lower bound for the integral of their difference.

\begin{proposition}\label{gap}
There exist $L\ge1$ and $\delta>0$ such that for all sufficiently
large dyadic $T$,
\begin{equation}\label{strict-growth}
 D_0:=\int\big(\psi(f_1)-\psi(f_2)\big)\dd\pi
      \ge(k+\delta)g_*\epsilon I
\end{equation}
at every minimizing center and every $s\in[T,2T]$ in the common
set of full measure for \eqref{push} above.
\end{proposition}

By \eqref{ordering}, $D_0=D_A+D_B$, where
\[
 D_A=\int\big(\psi(l)-\psi(f_2)\big)\dd\pi,\qquad
 D_B=\int\big(\psi(f_1)-\psi(l)\big)\dd\pi
\]
are both nonnegative.

To estimate the variation of $f$ in $y$ we use the Legendre
transform $u^*(\xi)=\sup_{y\in\Omega}(\xi\cdot y-u(y))$.
We adapt the argument of Delalande and M\'erigot
\cite[Theorem 2.1]{DM} to the function
$U(t)=\operatorname{sgn}(t)\sqrt{2\Phi(t)}$.

\begin{lemma}\label{energy}
Let $u,v$ be bounded convex functions on a bounded convex domain
$\Omega\subset\R^m$. Put $\ell=v^*-u^*$ and
$M=1+\operatorname{osc}_\Omega u+\operatorname{osc}_\Omega v$.
Then
\begin{equation}\label{convex-gap}
 \inf_a\int_\Omega |U(u-v)-a|^2\dd y
 \le CM\int_\Omega\big[\psi(\ell(Du))-\psi(u-v)\big]\dd y ,
\end{equation}
where $C$ depends only on $m,p$.
\end{lemma}

\begin{proof}
By \eqref{psi}, $|U'|^2=\psi^2/(2\Phi)\le C\psi'$ away from zero
and the inequality extends to zero. Also, for $h>0$,
\begin{equation}\label{psi-difference}
 \psi(x)-\psi(x-h)\asymp h(1+(|x|+h)/L)^{p-2}.
\end{equation}
Indeed, $\psi'(t)\asymp(1+|t|/L)^{p-2}$ gives the lower bound
and also the upper bound if $|x|>2h$. Otherwise the difference
is at most $2\psi(3h)$. All constants are independent of $L$.

First suppose $u$ is smooth with $D^2u>0$ near $\overline\Omega$.
Let $F=u^*$ and let $G$ be a mollification of $v^*$ by a
nonnegative smooth kernel of mass one. Then $DG\in\overline\Omega$
since the slopes of $v^*$ lie in $\overline\Omega$. Put
$\ell_G=G-F$. For fixed $y\in\Omega$ write
\[
 F_t=F+t\ell_G,\qquad H(t)=F_t^*(y),\qquad b(t)=-H'_+(t),
 \quad 0\le t<1 .
\]
Here $F_t^*$ is taken over $\R^m$. Since $F,G$ differ from the
support function of $\overline\Omega$ by bounded amounts, the
maximizers stay in a compact set for each $y$. Thus $H$ is convex
and Lipschitz. At $t=0$ the unique maximizer is $Du(y)$, so
\[
 b(0)=\ell_G(Du(y)),\qquad
 u(y)-G^*(y)=\int_0^1 b(t)\dd t\le\frac{b(0)+b(1/2)}2 ,
\]
since $b$ is nonincreasing. Thus $b(0)-b(1/2)$ is at most twice
$b(0)-u(y)+G^*(y)$. By \eqref{psi-difference},
\begin{equation}\label{half-gap}
 \psi(b(0))-\psi(b(1/2))
 \le C\big[\psi(b(0))-\psi(u(y)-G^*(y))\big].
\end{equation}

On $P=Du(\Omega)$, $F$ is smooth with $D^2F>0$. For $0<t<1/2$,
$DF_t$ is one-to-one on $P$ by convexity and $D^2F_t>0$ there.
Also $DF_t(P)\subset\Omega$ since $DG\in\overline\Omega$.
At $y=DF_t(\xi)$, $\xi\in P$, the maximizer is unique and
$b(t)=\ell_G(\xi)$. Differentiating $DF_t(\xi)=y$ at fixed $y$
gives $\xi'=-(D^2F_t)^{-1}D\ell_G$ and hence
\[
 -\frac{d}{dt}\psi(b(t))
 =\psi'(\ell_G(\xi))\langle(D^2F_t(\xi))^{-1}D\ell_G(\xi),D\ell_G(\xi)\rangle.
\]
For each $y$, $\psi(b)$ is nonincreasing. Its decrease on $[0,1/2]$
dominates the integral of this expression over the open set of
times when $y\in DF_t(P)$, even if $b$ has jumps elsewhere.
Integrating in $y$, changing variables and using \eqref{half-gap},
we obtain
\begin{align*}
 &C\int_\Omega [\psi(\ell_G(Du))-\psi(u-G^*)]\dd y\\
 &\quad\ge\int_0^{1/2}\int_P \psi'(\ell_G)
 \langle\operatorname{cof}(D^2F_t)D\ell_G,D\ell_G\rangle\dd\xi\dd t\\
 &\quad\ge c\int_\Omega\langle(D^2u)^{-1}Dw,Dw\rangle\dd y,
 \qquad w=U(\ell_G(Du)).
\end{align*}
For the last inequality restrict $D^2F_t\ge D^2F/2$ to the
hyperplane perpendicular to $D\ell_G$ and take determinants
(the cofactor is one if $m=1$). Then set $\xi=Du(y)$ and use
$D^2F(\xi)=(D^2u(y))^{-1}$ and $|U'|^2\le C\psi'$.

By the Brascamp--Lieb inequality \cite[Theorem 2.3]{DM} with
density $\rho=\exp(-(u-\inf_\Omega u)/M)$, $e^{-1}\le\rho\le1$,
\[
 \inf_a\int_\Omega(w-a)^2\dd y
 \le e\inf_a\int_\Omega(w-a)^2\rho\dd y
 \le eM\int_\Omega\langle(D^2u)^{-1}Dw,Dw\rangle\dd y .
\]
One can first exhaust $\Omega$ by smooth convex subdomains, since
$F(Du)=y\cdot Du-u$ makes $w$ smooth up to the boundary.
Since $v^*$ is Lipschitz, $G\to v^*$ uniformly as the radius of
mollification tends to zero. Hence $G^*\to v$ uniformly on $\Omega$.
This gives \eqref{convex-gap} with $U(\ell(Du))$ on the left.
For $x=\ell(Du)$ and $z=u-v$ we have $z\le x\le\sup_\Omega(u-v)$
by duality. Hence by Cauchy--Schwarz,
\[
 |U(x)-U(z)|^2\le C(x-z)(\psi(x)-\psi(z))
 \le CM(\psi(x)-\psi(z)).
\]
This proves \eqref{convex-gap} for smooth $u$.

In general take $0\in\Omega$ by translation. On
$\Omega_j=(1-1/j)\Omega$, $j\ge2$, mollify $u$ at radius
$\delta_j<\dist(\Omega_j,\partial\Omega)/2$ and add $|y|^2/j$.
Apply the estimate to the resulting $u_j$ and $v$ on $\Omega_j$.
The oscillations increase by at most $o(1)$. The conjugates on
$\Omega_j$ converge locally uniformly to $u^*,v^*$. Indeed, testing
at each fixed $y\in\Omega$ gives the lower bounds, while
$u_j^*(\xi)\le u^*(\xi)+\delta_j|\xi|$ and
$(v|_{\Omega_j})^*\le v^*$. All conjugates have a common Lipschitz
bound and their differences are uniformly bounded. Since
$Du_j\to Du$ almost everywhere, dominated convergence gives the
result, taking the averages for the minimizing constants.
\end{proof}

\begin{proof}[Proof of Proposition~\ref{gap}]
Suppose the assertion is false. Taking $L\to\infty$ and choosing
successively large dyadic $T$, we can find times $s\in[T,2T]$ in
the common set for \eqref{push} and minimizing centers such that
\begin{equation}\label{bad}
 D_0\le(k+o(1))g_*\epsilon I\le C\epsilon .
\end{equation}
By \eqref{scale},
\[
 \int_Q U(f)^2\dd q=2+o(1).
\]
Fix $\eta$ and apply Lemma~\ref{energy} on $K$ to
\[
 u(y)=-r_2(y)/N,\qquad v(y)=-r_1(y,\eta)/N .
\]
Both are convex by convexity of the bodies and $u-v=f(\cdot,\eta)$.
By symmetry for $H_2$ and by taking $\omega=\eta$ in $H_1$,
\[
 u^*(\xi/N)=H_2(\xi,\eta)/N,\qquad
 v^*(\xi/N)\le H_1(\xi,\eta)/N .
\]
On $E_2$, $\xi/N=Du(y_2)$ almost everywhere. Indeed, for fixed
$\eta$ the image of $\dd\mu$ on $E_2$ under $\xi\mapsto y_2$
is $g_2(y)\dd y$ by symmetry and the proof of \eqref{push}.
Thus $u$ is differentiable there almost everywhere and the
identity follows from the maximum condition. With $\ell=v^*-u^*$,
we have
$f_2\le\ell(Du(y_2))\le l$. Using $g_2\ge c$, integrating in
$\eta$ and denoting averages over $K$ by a bar, we obtain
\begin{equation}\label{base-variance}
 \int_Q |U(f)-\overline{U(f)}|^2\dd q
 \le C(1+o(R)/N)D_A=o(1).
\end{equation}
Here both radii have oscillation $o(R)$ uniformly in $\eta$ by
\eqref{bounded-speed}, and $D_A\le C\epsilon$ by \eqref{bad}.

We next estimate the angular derivatives.
For normals in $E_1$ let $\beta=\omega_1\cdot\eta$. Comparing
$X_1$ with $(y_1,\eta)$ in the definition of $H_1$, we have
$r_1(X_1)\beta\ge r_1(y_1,\eta)$, so $\beta=1-o(1)$ by
\eqref{bounded-speed}. At a point of angular differentiability,
the maximum condition implies
\[
 \beta N\nabla_\omega f(X_1)+r_1(X_1)(\eta-\beta\omega_1)=0 .
\]
By \eqref{push} this holds almost everywhere on $E_1$. Hence by
\eqref{ordering} and $1-\beta^2=|\eta-\beta\omega_1|^2$,
\[
 f_1-l\ge c\epsilon|\nabla_\omega f(X_1)|^2.
\]
By \eqref{psi-difference}, for $x\ge y$,
\[
 \psi(x)-\psi(y)\ge c\frac{\psi(x)}x\min\{x-y,|x|\},
\]
where the quotient is one at zero. Apply this with $x=f_1$,
$y=l$. By \eqref{push} and $g_1\ge c$,
\[
 \int_Q\frac{\psi(f)}f\min\{\epsilon|\nabla_\omega f|^2,|f|\}\dd q
 \le C D_B .
\]
Put $W=\operatorname{sgn}(f)\Phi(f)=U(f)|U(f)|/2$. On the set
where $\epsilon|\nabla_\omega f|^2\le|f|$, Cauchy--Schwarz bounds
the integral of $|\nabla_\omega W|=|\psi(f)||\nabla_\omega f|$ by
$C(I D_B/\epsilon)^{1/2}$. On the complement use
$|\nabla_\omega f|\le C/\epsilon$ from the proof of \eqref{center}.
Since $I\le C$, this gives
\begin{equation}\label{variation}
 \int_Q|\nabla_\omega W|\dd q
 \le C\big((D_B/\epsilon)^{1/2}+D_B/\epsilon\big).
\end{equation}

By \eqref{bad}, $D_B\le D_0\le C\epsilon$. Hence by \eqref{variation}
the averages $\bar W$ are bounded in $BV(S^{k-1})$. Passing to a
subsequence we may assume that $\bar W$ converges in $L^1(S^{k-1})$.
Since $W=U(f)|U(f)|/2$, averaging over pairs of points in $K$ and
applying Cauchy--Schwarz, we have
\[
 \int_Q|W-\bar W|\dd q
 \le C\|U(f)-\overline{U(f)}\|_{L^2(Q)}\|U(f)\|_{L^2(Q)}\to0
\]
by \eqref{base-variance}. Since $|K|\to|\Omega|$ and
$|a-b|^2\le2\big|a\,|a|-b\,|b|\big|$ for real $a,b$,
we obtain, extending by zero to $Q_*=\Omega\times S^{k-1}$,
\[
 U(f)\longrightarrow\phi(\omega)\quad\text{in }L^2(Q_*),
 \qquad \int_{Q_*}\phi^2\dd q=2 .
\]
Passing to a further subsequence we may assume $U(f)\to\phi$ almost
everywhere. At each point of convergence, $f$ stays bounded since
$2\Phi(t)\ge c_p|t|^p$ for $|t|\ge1$. As $L\to\infty$, both $U$ and
$\psi$ converge to the identity uniformly on bounded sets. Thus
$f,\psi(f)\to\phi$ almost everywhere and also in $L^1(Q_*)$ by the
$L^p$ bound on $f$ and $|\psi(f)|\le|f|$. Moreover,
$U(f)^2\to\phi^2$ in $L^1(Q_*)$. Since $0\le f\psi(f)\le U(f)^2$,
we have $I\to\int_{Q_*}\phi^2\dd q=2$. By \eqref{center},
\[
 \int_{Q_*}\phi\dd q=0,\qquad \int_{Q_*}\omega\phi\dd q=0 .
\]

We next prove
\begin{equation}\label{angle-bound}
 \liminf\frac{D_A}{g_*\epsilon}
 \ge \frac12\int_{Q_*}|\nabla_\omega\phi|^2\dd q .
\end{equation}
Let $\Psi_\epsilon$ be the time $\epsilon$ map of a smooth tangent
vector field $V$ on $S^{k-1}$. Evaluating $H_1$ at
$(y_2,\Psi_\epsilon(\eta))$, we have
\[
 l\ge f(y_2,\Psi_\epsilon(\eta))-
 \frac{r_1(y_2,\Psi_\epsilon(\eta))}{N}
               (1-\Psi_\epsilon(\eta)\cdot\eta).
\]
Since $\psi$ is increasing and $1$-Lipschitz, on $E_2$ we have
\[
 \psi(l)-\psi(f_2)\ge
 \psi(f(y_2,\Psi_\epsilon(\eta)))-\psi(f_2)
 -\tfrac12\epsilon(1+o(1))|V(\eta)|^2-O(\epsilon^2),
\]
where we used \eqref{bounded-speed} and
$1-\Psi_\epsilon(\eta)\cdot\eta=\epsilon^2|V(\eta)|^2/2+O(\epsilon^3)$.
The integrand in $D_A$ is nonnegative off $E_2$. On $E_2$ the
image measure under $(\xi,\eta)\mapsto(y_2,\eta)$ is
$g_2(y_2)\dd y_2\dd A(\eta)$. Changing variables
$\omega=\Psi_\epsilon(\eta)$ in the first term, we have
$|\det D\Psi_\epsilon^{-1}(\omega)|=1-\epsilon\operatorname{div}V(\omega)
+O(\epsilon^2)$. By \eqref{bounded-speed} and the $L^1$ convergence
of $\psi(f)$, we obtain
\[
 \liminf\frac{D_A}{g_*\epsilon}
 \ge\int_{Q_*}\left(-\phi\operatorname{div}V-\frac12|V|^2\right)\dd q .
\]
By duality $\phi\in H^1(S^{k-1})$. Taking the supremum over $V$,
we obtain \eqref{angle-bound}.

The eigenvalues of $-\Delta_{S^{k-1}}$ are $j(j+k-2)$, $j=0,1,\ldots$.
Since $\phi$ is orthogonal to the constants and the first spherical
harmonics, only $j\ge2$ occur. Hence by \eqref{angle-bound},
\eqref{bad} and $I\to2$,
\[
 2k=k\int_{Q_*}\phi^2\dd q
 \le\frac12\int_{Q_*}|\nabla_\omega\phi|^2\dd q
 \le\liminf\frac{D_A}{g_*\epsilon}
 \le\limsup\frac{D_0}{g_*\epsilon}\le2k .
\]
Thus equality holds throughout and $D_B=D_0-D_A=o(\epsilon)$. By \eqref{variation},
$\int_Q|\nabla_\omega W|\dd q\to0$. It follows that the limit
$\phi|\phi|/2$ of $\bar W$ is constant on $S^{k-1}$, since $k\ge2$.
Hence $\phi$ is constant, contrary to $\int_{Q_*}\phi\dd q=0$ and
$\int_{Q_*}\phi^2\dd q=2$.
\end{proof}

\begin{proof}[Proof of uniqueness in Theorem~\ref{classification}\,(ii) for $k\ge2$]
Fix $L$ and $\delta$ as in Proposition~\ref{gap}. By \eqref{scale}
the minimizing centers lie in the interior of $B_{R/4}$, so locally
in $s$ we may minimize over a fixed compact set. By the secant
bounds for $r_i$ and $-NJ_N\ge J$ in \eqref{modular}, $N(s,a)$ is
locally Lipschitz in $s$ uniformly in $a$. The same holds for
$N_T$, up to the endpoints of $[T,2T]$.

Fix $s$ in the common set for \eqref{push} at which $N_T$ is
differentiable. Let $a$ be a minimizing center and $N=N_T(s)$.
At this $s$ the secant bounds and the proof of \eqref{push}
allow differentiation under the integral at fixed $a$. Since
$N(\cdot,a)$ touches $N_T$ from above and $-NJ_N\ge J$, we have
\[
 N_T'=\partial_s N(s,a),\qquad -NJ_N\frac{N_T'}N=J_s .
\]
By \eqref{modular} and $R'/R=g_*/R^k$,
\begin{align*}
 -N J_N&=J+\int_Q\int_0^f u\psi'(u)
       (r_2/R+\epsilon u)^{k-1}\dd u\dd q=I+o(1),\\
 R^{k-1}N J_s
 &=\int_Q\psi(f)(g_1-g_2)\dd q
       -(k-1)g_*\epsilon J\\
 &\quad-\int_Q g_2\int_0^f\psi'(u)
       \left[\left(1+\frac{Nu}{r_2}\right)^{k-1}-1\right]\dd u\dd q .
\end{align*}
Since $\epsilon|f|=o(1)$ uniformly,
\[
 \left(1+\frac{Nu}{r_2}\right)^{k-1}-1
 =(k-1+o(1))\epsilon u\qquad (|u|\le |f|).
\]
Using $\int_0^f u\psi'(u)\dd u=f\psi(f)-\Phi(f)$ and
$\int_Q\Phi(f)\dd q=J+o(1)$, we get
\[
 R^{k-1}N J_s=\int_Q\psi(f)(g_1-g_2)\dd q
             -(k-1)g_*\epsilon I+o(\epsilon).
\]

By \eqref{push}, \eqref{strict-growth} and $|\psi(f)|\le C_L\epsilon^{1-p}$,
\begin{align*}
 \int_Q\psi(f)(g_1-g_2)\dd q
 &=D_0-\int_{\overline Q}\psi(f)\dd(\nu_1-\nu_2)\\
 &\ge (k+\delta)g_*\epsilon I-C_L\epsilon^{1-p}e(s).
\end{align*}
Combining these inequalities and using $c\le I\le C$ by
\eqref{psi} and \eqref{scale}, we obtain for large $T$,
\begin{equation}\label{growth}
 \frac{N_T'}{N_T}\ge
 \frac{1+\delta/2}{ks}-\frac{C_L e(s)}{R^k\epsilon^p}.
\end{equation}
By \eqref{scale}, $\epsilon\ge c/T$. Hence by \eqref{lost-flux},
\[
 \int_T^{2T}\frac{C_L e(s)}{R^k\epsilon^p}\dd s
 \le C'_L T^{p-1}\int_T^{2T}e(s)\dd s=o(1).
\]

At $s=2T$ we compare the minima over $K_T$ and $K_{2T}$. Take the
minimizing center and scale for either base. By \eqref{scalar} the
integrands agree on the intersection and are bounded by
$C_L\epsilon^{-p}\le C'_LT^p$ on the union. Hence the change in
$J$ is at most
\[
 C_L'T^p |K_T\mathbin{\triangle} K_{2T}|=o(1)
\]
by \eqref{small-base}. Since $-NJ_N\ge J$, the scale for which
$J=1$ changes by a factor $1+o(1)$. Interchanging the two bases,
we obtain
\[
 \frac{N_{2T}(2T)}{N_T(2T)}\to1 .
\]
Integrating \eqref{growth} over $[T,2T]$ and using $R_{2T}=2^{1/k}R_T$,
we obtain
\[
 \frac{N_{2T}(2T)}{R_{2T}}
 \ge 2^{\delta/(4k)}\frac{N_T(T)}{R_T}
\]
for all sufficiently large dyadic $T$. This is \eqref{faster} with
$c=2^{\delta/(4k)}>1$. Iteration contradicts \eqref{scale}.
Thus every solution coincides with the symmetric solution after a
translation along $\R^k$ taking its extinction point to $z=0$.
\end{proof}

\section*{AI Disclosure}
This work was completed with the assistance of ChatGPT 6.3 Astra.

\end{document}